\documentclass[11pt,leqno]{amsart}
\usepackage[a4paper,textwidth=150mm,textheight=222mm,centering,headheight=10pt]{geometry}
\usepackage{amsmath,amssymb,mathtools,booktabs,array}
\usepackage[expansion=false]{microtype}
\usepackage[hidelinks]{hyperref}
\numberwithin{equation}{section}
\newcommand{\R}{\mathbb R}
\newcommand{\CP}{\mathbb{CP}}
\DeclareMathOperator{\Spec}{Spec}
\DeclareMathOperator{\tr}{tr}
\newtheorem{theorem}{Theorem}[section]
\newtheorem{proposition}[theorem]{Proposition}
\newtheorem{lemma}[theorem]{Lemma}
\newtheorem{corollary}[theorem]{Corollary}
\theoremstyle{remark}

\title[Laplace eigenvalues and Hopf quotients]{Laplace eigenvalues of minimal isoparametric\\ hypersurfaces and their Hopf quotients}
\author[J. Q. Ge]{Jianquan Ge}
\address{School of Mathematical Sciences, Beijing Normal University,
Beijing 100875, P. R. China}
\email{jqge@bnu.edu.cn}
\author[X. Yang]{Xize Yang$^{*}$}
\address{Chern Institute of Mathematics and LPMC, Nankai University,
Tianjin 300071, P. R. China}
\email{xize.yang@nankai.edu.cn}
\thanks{$^{*}$ Corresponding author.}
\thanks{J. Ge is partially supported by the NSFC (No. 12571049) and the Fundamental Research Funds for the Central Universities.}
\date{}
\hypersetup{pdftitle={Laplace eigenvalues of minimal isoparametric hypersurfaces and their Hopf quotients},pdfauthor={Jianquan Ge and Xize Yang}}
\begin{document}
\begin{abstract}
We prove that the second distinct positive Laplace
eigenvalue of any closed connected embedded minimal
isoparametric hypersurface $N^{2m}\subset S^{2m+1}(1)$ whose foliation admits a compatible complex
Hopf fibration is $4m$, and determine the first positive eigenvalue of every
Hopf quotient $M^{2m-1}\subset\CP^m(4)$ of $N^{2m}$, thus determine the first positive eigenvalue of all closed connected embedded minimal
isoparametric hypersurfaces in $\CP^m(4)$. The first positive eigenvalue of $M^{2m-1}$ equals $4m$ except for the
homogeneous hypersurfaces of types D and E in $\CP^9(4)$ and
$\CP^{15}(4)$, where it is $(306-6\sqrt{401})/5$ and
$(290-2\sqrt{2785})/3$, respectively. Both exceptional values exceed
$4m$, which is different from the spherical case of the Yau conjecture proved by Tang and Yan in 2013. 
\end{abstract}
\maketitle

\section{Introduction}
Let $N^n\subset S^{n+1}(1)$ be a closed connected embedded minimal
hypersurface with the induced metric. We use the nonnegative Laplacian
$\Delta=-\operatorname{div}\nabla$ and list its distinct eigenvalues as
\begin{equation}\label{eq:distinct-spectrum}
0=\lambda_0(N)<\lambda_1(N)<\lambda_2(N)<\cdots.
\end{equation}
In particular, $\lambda_2$ denotes the second positive spectral value,
with multiplicities omitted. If $x:N\hookrightarrow S^{n+1}(1)$ is
the position vector, then $\Delta x=nx$ componentwise
\cite{Takahashi}.
Yau's conjecture \cite{YauProblem} states that $\lambda_1(N)=n$, which was proved by Tang and Yan \cite{TY} when $N$ is
isoparametric (see a new spinorial proof in \cite{GY}). Earlier homogeneous calculations appear in
\cite{MU1980,MOU1984}. Related results for focal submanifolds were
obtained in \cite{TXY}.

For minimal isoparametric hypersurfaces with four principal curvatures,
Solomon \cite{Solomon} obtained the eigenvalue $2n$ from quadratic
forms on the ambient space. This construction applies both to the
families of Ozeki--Takeuchi and Ferus--Karcher--M\"unzner
(OT--FKM) and to the two remaining homogeneous families. Tang and Yan
\cite{TYcritical} studied eigenfunctions at $n$, $2n$, and $3n$ and
their critical sets. The occurrence of $2n$ gives
$\lambda_2(N)\le2n$. Equality requires excluding the interval $(n,2n)$. Ball, Madnick and
Semmelmann \cite{BMS} determined the first three distinct spectral
values in the quartic cases $(1,1)$ and $(2,2)$ in their work on the
Morse index.

We consider spherical isoparametric foliations that admit complex Hopf quotients.
An orthogonal complex structure $J$ on $\R^{2m+2}$ is
\emph{compatible} with a foliation of $S^{2m+1}$ if the orbit
of each $x$ under the circle $S_J^1=\{e^{tJ}:t\in\R\}$ lies in the
leaf through $x$. The associated Hopf map
$\pi_J:S^{2m+1}(1)\to\CP^m(4)$ sends each regular leaf to an
isoparametric hypersurface. Here $\CP^m(4)$ carries the Fubini--Study
metric of holomorphic sectional curvature $4$.
The complete classification of these projections is due to
Dom\'inguez-V\'azquez \cite{DV} and
Dom\'inguez-V\'azquez--Kollross \cite{DK}.

\begin{theorem}\label{thm:spherical-main}\label{thm:main}\label{thm:even-main}
Let $N^{2m}\subset S^{2m+1}(1)$ be a closed connected embedded minimal
isoparametric hypersurface whose foliation admits a compatible
orthogonal complex structure. Then
\begin{equation}\label{eq:spherical-low-spectrum}
\Spec(\Delta_N)\cap[0,4m]=\{0,2m,4m\}.
\end{equation}
Every eigenfunction at $2m$ is antipodally odd, and every eigenfunction
at $4m$ is antipodally even. Thus $\lambda_2(N)=4m$, and $4m$ is also
the first positive eigenvalue on even functions.
\end{theorem}

Corollary~\ref{cor:all-quartic} gives the corresponding spherical
statement for every quartic family, including the non-FKM family
$(2,2)$, which admits no compatible orthogonal complex structure. In particular, it
proves  $\lambda_2(N^{n})=2n$ for all  $g=4$ cases in $S^{n+1}(1)$.

The same even estimate controls the spectrum of the projective
quotient. Pullback under the Hopf map identifies quotient eigenfunctions
with circle-invariant eigenfunctions on $N$. Such functions are even,
since $e^{\pi J}=-I$, so Theorem~\ref{thm:spherical-main} gives the
lower bound $4m$ for their positive eigenvalues. Equality depends on
whether the $4m$-eigenspace has a nonzero vector fixed by the chosen
circle. Two compatible circles on the same spherical foliation can
give quotients with different first eigenvalues.

Ge and Huang \cite{GH} constructed quotient eigenfunctions with
eigenvalue $4m$ and estimated their multiplicity. If $P_0,P_1$ are
the first two symmetric matrices in their defining Clifford system,
the coordinates in their proof select the circle generated by
$-P_0P_1$. Theorem~\ref{thm:spherical-main} gives the
matching lower bound for this quotient. To determine the first
eigenvalue for every quotient, one must also consider the other
compatible circles on the same spherical foliation.

\begin{theorem}\label{thm:projective-main}
Let $M^{2m-1}\subset\CP^m(4)$ be a closed connected embedded minimal
isoparametric hypersurface. Then
\begin{equation}\label{eq:projective-first-eigenvalue}
\lambda_1(M)=
\begin{cases}
\displaystyle\frac{306-6\sqrt{401}}5,
 &M\text{ is of homogeneous type D in }\CP^9,\\[6pt]
\displaystyle\frac{290-2\sqrt{2785}}3,
 &M\text{ is of homogeneous type E in }\CP^{15},\\[6pt]
4m,&\text{otherwise}.
\end{cases}
\end{equation}
In particular, $\lambda_1(M)\ge4m$, with equality except in the two
stated congruence classes.
\end{theorem}

Here type D is the scalar Hopf quotient of the minimal principal
$\mathrm U(5)$-orbit in $\Lambda^2\mathbb C^5$, whose spherical
multiplicities are $(4,5)$. Type E is the central-circle quotient of
the minimal principal orbit of
$\operatorname{Spin}(10)\cdot\mathrm U(1)$ on its real
$32$-dimensional isotropy representation, with ordered Clifford
multiplicities $(9,6)$. These are the classes in Takagi's
classification \cite{Takagi1973}. Subtracting $4m$ from each
exceptional value gives
\begin{equation}\label{eq:projective-exceptional-gaps}
\frac{306-6\sqrt{401}}5-36=\frac{48}{21+\sqrt{401}}>0,
\qquad
\frac{290-2\sqrt{2785}}3-60=\frac{160}{55+\sqrt{2785}}>0.
\end{equation}
These examples disprove the proposed identity $\lambda_1=4m$ for all
closed embedded minimal real hypersurfaces of $\CP^m(4)$ discussed
in \cite{GH}. There is also a distinction within the OT--FKM class.
Ge and Huang define this class by the spherical lift in
\cite[Section 1]{GH}. With that definition, the homogeneous type-E
quotient is a counterexample to the assertion of
\cite[Theorem 1.2]{GH} that $4m$ occurs on every such quotient.
We identify their circle in \eqref{eq:gh-canonical-generator}.

For comparison, the general estimate of Mart\'inez and Ros
\cite[Corollary 3.3 and the following remark]{MR1984} is
$\lambda_1<4(2m^2-1)/(2m-1)$ for closed minimal real hypersurfaces
of $\CP^m(4)$, $m\ge2$. Both exceptional values satisfy this bound.

To see how the spherical estimates enter both theorems, put $n=2m$.
For a minimal quartic leaf with both multiplicities at least two, let $x$ and
$\nu$ denote its position and unit normal, respectively. Their components
satisfy $\Delta x=nx$ and $\Delta\nu=3n\nu$
by \eqref{odd-eq-quartic-vector-eigenvalues}. An odd eigenfunction
with eigenvalue in $(n,2n]$ is therefore orthogonal to the components
of both vectors. Along a normal geodesic the position vector is
$y(t)=\cos t\,x+\sin t\,\nu$, so extending the function in the normal
direction preserves orthogonality to every linear function of $y$.
Oddness eliminates the spherical harmonics of degrees zero and two.
The degree-three eigenvalue $3(n+3)$ then bounds the energy of the
extension. Section~\ref{odd-sec-extension} transfers this bound to
the leaf, using a weight that vanishes at the focal leaves when one
multiplicity is two.

For an even function of mean zero the first obstruction is degree two. For a
symmetric matrix $A$, expansion of $y(t)^{\mathsf T}Ay(t)$ gives
three coefficient functions on the leaf, namely $x^{\mathsf T}Ax$,
$x^{\mathsf T}A\nu$ and $\nu^{\mathsf T}A\nu$. On an OT--FKM leaf
their span as $A$ varies is invariant under $\Delta$. The Clifford relations reduce
the Laplacian on that span to matrices of order at most three. On the
orthogonal complement, the extension has no spherical harmonic of
degree below four. Combining these two estimates gives the even
spectral gap in Section~\ref{sec:finite-core}. When one multiplicity is one,
Section~\ref{sec:one-spectrum} adapts the weight at the focal leaves
and describes both low eigenspaces explicitly. For the exceptional
quartic and the sextic lift, Sections~\ref{exc-section} and
\ref{six-section} reduce the calculation to finitely many
representation spaces on homogeneous orbits.

Section~\ref{sec:spherical-completion} combines the parity estimates.
For the projective theorem, the remaining question is whether a
$2n$-eigenfunction is fixed by the chosen circle. In the two cases
where none is fixed, we determine the smallest higher eigenvalue
that descends to the quotient. The first eigenspaces of the
homogeneous exceptions turn out to be adjoint representations.
Corollary~\ref{cor:first-map} explains the resulting obstruction to
immersions by first eigenfunctions.

\section{Geometric and spectral preliminaries}
\label{sec:prelim}\label{sec:preliminaries}

For a closed Riemannian manifold $X$ let
$\mathcal E_\lambda(X)=\ker(\Delta_X-\lambda I)$ denote the
eigenspace of complex-valued functions. We use the induced $L^2$
inner product. Since $\Delta_X$ preserves real functions, the complex
dimension of $\mathcal E_\lambda(X)$ equals the real dimension of
its real-valued part. For a nonzero smooth function $u$ on $X$,
write
\begin{equation}\label{eq:rayleigh-quotient}
 \mathcal R_X(u)=\frac{\int_X|\nabla u|^2\,dV_X}
                       {\int_X|u|^2\,dV_X}.
\end{equation}

Every spherical submanifold $N$ considered below is preserved by the
antipodal isometry $x\mapsto -x$. Its pullback therefore commutes
with $\Delta_N$, giving the orthogonal decomposition
\begin{equation}\label{eq:parity-eigenspaces}
 \begin{gathered}
 L^2_\pm(N)=\{u\in L^2(N):u(-x)=\pm u(x)\},\qquad
 \mathcal E_\lambda^\pm(N)=\mathcal E_\lambda(N)\cap L^2_\pm(N),\\
 \mathcal E_\lambda(N)=\mathcal E_\lambda^+(N)\oplus
                       \mathcal E_\lambda^-(N).
 \end{gathered}
\end{equation}
$\lambda$ is called an even (resp. odd) eigenvalue if $ \mathcal E_\lambda^+(N)\neq\{0\}$ (resp. $\mathcal E_\lambda^-(N)\neq\{0\}$).

If $N\subset S^{2m+1}(1)$ is also invariant under the Hopf circle
$S_J^1=\{e^{tJ}:t\in\R\}$, its image $M_J=\pi_J(N)$ inherits the
quotient metric from the Hopf map $\pi_J:S^{2m+1}(1)\to\CP^m(4)$.
A function $u$ on $N$ is \emph{basic} if it is constant on the circle
orbits, or equivalently if $u(e^{tJ}x)=u(x)$ for all $x,t$.
The following identity relates this invariance to
\eqref{eq:parity-eigenspaces}.

\begin{proposition}\label{prop:basic-spectrum}
Let $N^{2m}\subset S^{2m+1}(1)$ be a closed embedded hypersurface
invariant under $S_J^1$. Then $M_J=\pi_J(N)$ is a closed embedded
hypersurface of $\CP^m(4)$, and $\pi_J|_N:N\to M_J$ is a
Riemannian submersion with geodesic fibers of length $2\pi$.
Moreover, $N$ is minimal if and only if $M_J$ is minimal, and
\begin{equation}\label{eq:basic-laplacian}
 \Delta_N(f\circ\pi_J)=(\Delta_{M_J}f)\circ\pi_J,
 \qquad f\in C^\infty(M_J).
\end{equation}
If the superscript $S_J^1$ denotes the subspace fixed by the circle (i.e., basic functions), 
then 
\begin{equation}\label{eq:basic-eigenspaces}
 (\pi_J|_N)^*\mathcal E_\lambda(M_J)
 =\mathcal E_\lambda(N)^{S_J^1}\subseteq\mathcal E_\lambda^+(N).
\end{equation}
\end{proposition}

\begin{proof}
The Hopf action is free. The induced map
$N/S_J^1\to\CP^m(4)$ is an injective immersion and hence, by
compactness, an embedding. The restricted Hopf map is a Riemannian
submersion. Its fibers are great circles of the ambient sphere,
so they are geodesics of $N$ and have length $2\pi$.

The horizontal lift of a local unit normal to $M_J$ is normal to $N$.
The second fundamental forms agree on horizontal tangent vectors,
whereas the normal curvature in the unit vertical direction $Jx$
is zero. Their unnormalized traces therefore agree, proving the
minimality assertion by the submersion formulas \cite{ONeill1966}.

Equation~\eqref{eq:basic-laplacian} is the basic-function Laplacian
formula for a Riemannian submersion with geodesic fibers
\cite{BB1982}. Indeed, the horizontal trace of the Hessian is the
pullback of the base trace, and the vertical trace vanishes. Fiber integration shows that
$f\mapsto(2\pi)^{-1/2}f\circ\pi_J$ is a unitary map onto the basic
$L^2$ subspace. Every smooth basic function descends to $M_J$, so
\eqref{eq:basic-laplacian} identifies the eigenspaces.
Finally, $e^{\pi J}=-I$, which proves that basic functions are even.
\end{proof}

Thus it suffices to determine the even spectrum up to $4m$ and then
test the circle action on the last eigenspace. In fact, whenever the
first positive even eigenvalue on $N^{2m}$ is $4m$,
\eqref{eq:basic-eigenspaces} gives
\begin{equation}\label{eq:basic-equality-test}
 \lambda_1(M_J)\ge 4m,\qquad
 \lambda_1(M_J)=4m\quad\Longleftrightarrow\quad
 \mathcal E_{4m}(N)^{S_J^1}\ne\{0\}.
\end{equation}
To apply this criterion we need both the list of possible lifts
and the compatible circles on each lift.

By M\"unzner's structure equations, the number $g$ of distinct principal curvatures
of a spherical isoparametric hypersurface belongs to $\{1,2,3,4,6\}$
\cite{Munzner1980,Munzner1981}. The classification for $g=4$ consists of
the OT--FKM foliations \cite{FKM} and the two homogeneous non-FKM
foliations with multiplicities $(2,2)$ and $(4,5)$ \cite{ChiIV}.
In complex projective space, isoparametricity means that nearby
parallel hypersurfaces have constant mean curvature \cite{GTY}.
Throughout the paper, $g$ and the principal curvature multiplicities
refer to the spherical lift.

We use the following classification in the form given by
\cite[Proposition 2.1 and Remark 2.2]{DV} and
\cite[Corollary 1.4 and Tables 2--3]{DK}.
\begin{proposition}\label{prop:complete-projective-list}
The spherical lift of a closed connected embedded isoparametric
hypersurface of $\CP^m(4)$ belongs to one of the following classes.
\begin{enumerate}
\item $g=2$, $S^{2p+1}(r)\times S^{2q+1}(\sqrt{1-r^2})$, with the Hopf action
preserving both factors,
\item $g=4$, OT--FKM foliations with positive multiplicities,
\item $g=4$, the non-FKM one with multiplicities $(4,5)$ associated with
$\mathrm{SO}(10)/\mathrm U(5)$,
\item $g=6$, the foliation with multiplicities $(1,1)$ associated with $G_2/\mathrm{SO}(4)$.
\end{enumerate}
The third class has two inequivalent Hopf projections to $\CP^9$,
one homogeneous and one inhomogeneous. The fourth has one projection
to $\CP^3$, which is inhomogeneous. The OT--FKM projection classes are
listed in \cite[Tables 2--3]{DK}, including those arising from the
two foliations with ordered multiplicities $(8,7)$.
\end{proposition}

The $g=4$ and $g=6$ foliations with multiplicities $(2,2)$ admit
no compatible complex structure \cite[Proposition 2.3]{DV}. Neither
$g=1$ nor $g=3$ occurs. Every spherical isoparametric foliation has a
unique minimal regular leaf. The Hopf submersion therefore identifies
the minimal projective leaf with its spherical minimal lift.

For a product lift the separation of the two sphere factors gives
the parity decomposition explicitly. We first allow arbitrary factor
dimensions and then determine which eigenfunctions descend when the
factors carry a Hopf action.
\begin{proposition}\label{prop:product}
Let $p,q\ge1$ and $p+q=n$. On the minimal Clifford hypersurface
\[
N=S^p(\sqrt{p/n})\times S^q(\sqrt{q/n}),
\]
the spectrum in $[0,2n]$ is $\{0,n,2n\}$. The first positive even
eigenvalue is $2n$, and the only odd eigenvalue in $(0,2n]$ is $n$.
\end{proposition}
\begin{proof}
Let $Y_k$ and $Z_\ell$ be spherical harmonics of degrees $k$ and
$\ell$ on the two factors. Their products span a complete orthogonal
decomposition, and $u(x,y)=Y_k(x)Z_\ell(y)$ satisfies
\begin{equation}\label{eq:clifford-product-spectrum}
 \begin{gathered}
 \Delta_Nu=\lambda_{k,\ell}u,\qquad
 u(-x,-y)=(-1)^{k+\ell}u(x,y),\\
 \lambda_{k,\ell}=n\left(\frac{k(k+p-1)}p+
                 \frac{\ell(\ell+q-1)}q\right).
 \end{gathered}
\end{equation}
For $k+\ell=1$ this gives $\lambda_{k,\ell}=n$. For $k+\ell\ge2$,
the inequalities $k(k+p-1)/p\ge k$ and
$\ell(\ell+q-1)/q\ge\ell$ give $\lambda_{k,\ell}\ge2n$, with
equality only at $(k,\ell)=(1,1)$. The parity in
\eqref{eq:clifford-product-spectrum} is even there. Every remaining
odd pair has $k+\ell\ge3$ and hence $\lambda_{k,\ell}\ge3n$.
\end{proof}

\begin{proposition}\label{prop:reducible}
Every closed connected embedded minimal isoparametric hypersurface of
$\CP^m(4)$ whose
spherical lift has two principal curvatures satisfies
$\lambda_1=4m$.
\end{proposition}

\begin{proof}
The spherical product foliation is defined by an orthogonal splitting
$V=V_1\oplus V_2$ and the quadratic form
$Q(x_1,x_2)=|x_1|^2-|x_2|^2$ on the unit sphere. Compatibility of
$J$ with this foliation implies that $e^{tJ}$ preserves $Q$.
Differentiating shows that $J$ commutes with
$\operatorname{diag}(I,-I)$, so each $V_i$ is $J$-invariant and has
even real dimension. Choose complex coordinates for these restrictions
of $J$. The minimal leaf then has the form
\[
 N=S^{2p+1}(r)\times S^{2q+1}(s),\qquad
 p,q\ge0,\quad p+q=m-1,
\]
where
\[
 r^2=\frac{2p+1}{2m},\qquad s^2=\frac{2q+1}{2m},
\]
and the Hopf action is simultaneous scalar multiplication on the two factors.

By Proposition~\ref{prop:product} the first positive even eigenvalue
on $N$ is $4m$. To apply \eqref{eq:basic-equality-test}, take
$u(z,w)=z_1\overline{w_1}$ in the complex coordinates on the two
factors. Then
\[
 u(e^{it}z,e^{it}w)=u(z,w),\qquad \Delta_Nu=\lambda_{1,1}u=4m u
\]
by \eqref{eq:clifford-product-spectrum}. Its real part $\mathrm{Re}(u)$ is basic and descends to a
nonconstant $4m$-eigenfunction on $M_J$. This proves equality also for $m=1$.
\end{proof}

\section{A spectral gap for odd functions on quartic hypersurfaces}
\label{odd-sec-extension}

Let $N^n\subset S^{n+1}(1)$ be the minimal regular leaf of an
isoparametric foliation with four principal curvatures and multiplicities
$a,b,a,b$, where $a,b\ge2$. Put $m=a+b$, so that $n=2m$. Let $x$
denote the position vector and $\nu$ a global unit normal. The
Cartan--M\"unzner polynomial $F$ has degree four. Its restriction $f=F|_{S^{n+1}(1)}$ to the
sphere is even, so its normalized spherical gradient, and hence
either choice of $\nu$, is odd on $N$. We write $x_j$ and $\nu_j$
for the components in an orthonormal basis of $\mathbb R^{n+2}$.
The Rayleigh quotient $\mathcal R_N$ is defined in
\eqref{eq:rayleigh-quotient}.

\begin{theorem}\label{odd-thm-extension-gap}
If a nonzero smooth real-valued function $u$ on $N$ satisfies
\begin{equation}\label{odd-eq-orthogonality}
 u(-x)=-u(x),\qquad
 \int_N u x_j\,dV=\int_N u\nu_j\,dV=0
 \quad(1\le j\le n+2),
\end{equation}
then $\mathcal R_N(u)>2n$. Consequently, the odd spectrum satisfies
\[
 \Spec(\Delta|_{L^2_-(N)})\cap(0,2n]=\{n\}.
\]
\end{theorem}

The two moment conditions in \eqref{odd-eq-orthogonality} have a
geometric interpretation. Along a normal geodesic, each ambient
coordinate is a linear combination of $x_j$ and $\nu_j$. Extending
$u$ along these geodesics, as in Tang and Yan \cite{TY}, therefore
gives a function orthogonal to every linear spherical harmonic, even
after multiplication by a weight depending on normal distance. The
extension is odd, so its first possible spherical harmonic has
degree three. To transfer this bound to $N$, we compute the energy
of the extension in each principal direction.

Choose the normal so that the principal curvatures of $S=-d\nu$ are
$\cot\theta_\alpha$, where
$\theta_\alpha=\theta_1+(\alpha-1)\pi/4$ for $1\le\alpha\le4$ and
$0<\theta_1<\pi/4$. Their multiplicities are $a,b,a,b$ in this
order. The minimality equation $2a\cot(2\theta_1)-2b\tan(2\theta_1)=0$
gives
\begin{equation}\label{odd-eq-minimal-angle}
 \sin^2(2\theta_1)=\frac am,\qquad \cos^2(2\theta_1)=\frac bm.
\end{equation}
The normal map and the signed distances to the two focal leaves
$M_-$ and $M_+$ are
\begin{equation}\label{odd-eq-normal-map}
 \Phi(x,t)=\cos t\,x+\sin t\,\nu(x),\qquad
 t_-=\theta_1-\pi/4,\quad t_+=\theta_1 .
\end{equation}
The map $\Phi$ is a diffeomorphism from $N\times(t_-,t_+)$ onto
$S^{n+1}\setminus(M_-\cup M_+)$
\cite{Munzner1980,Munzner1981} (see also
\cite[Sections 2.2--2.8]{FKM} and \cite{TY}).
Since $\Phi(-x,t)=-\Phi(x,t)$, the antipodal map preserves $t$.

Let $E_\alpha$ be the principal distribution for $\cot\theta_\alpha$.
Differentiation of \eqref{odd-eq-normal-map} gives
\begin{equation}\label{odd-eq-principal-scale}
 d\Phi_{(x,t)}(Z,0)=k_\alpha(t)Z,\qquad
 k_\alpha(t)=\frac{\sin(\theta_\alpha-t)}{\sin\theta_\alpha},
 \qquad Z\in E_\alpha(x).
\end{equation}
The normal geodesics have unit speed and meet each parallel leaf
orthogonally. Thus the metric and volume form are
\begin{equation}\label{odd-eq-normal-metric}
 \Phi^*g_{S^{n+1}}
 =dt^2+\sum_{\alpha=1}^4 k_\alpha(t)^2g_N|_{E_\alpha},
 \qquad
 \Phi^*dV_{S^{n+1}}=J(t)\,dt\,dV_N .
\end{equation}
Multiplying the four factors in \eqref{odd-eq-principal-scale}
with their multiplicities yields
\begin{equation}\label{odd-eq-jacobian}
 J(t)=\frac{\sin^a\!\bigl(2(\theta_1-t)\bigr)
                 \cos^b\!\bigl(2(\theta_1-t)\bigr)}{D},
 \qquad
 D=\sin^a(2\theta_1)\cos^b(2\theta_1).
\end{equation}
The orders of vanishing of $J$ at $t_-$ and $t_+$ are $b$ and $a$,
respectively. Each $k_\alpha$ has at most a simple zero there, so
$Jk_\alpha^{-2}$ is integrable at both endpoints for $a,b\ge2$.

For a nonzero smooth real weight $\rho$ on $[t_-,t_+]$, define
\begin{equation}\label{odd-eq-weighted-coefficients}
 \begin{aligned}
 M_\rho&=\int_{t_-}^{t_+}J\rho^2\,dt,&
 A_\rho&=\frac1{M_\rho}\int_{t_-}^{t_+}J(\rho')^2\,dt,\\
 T_{\rho,\alpha}&=\frac1{M_\rho}
            \int_{t_-}^{t_+}J\rho^2 k_\alpha^{-2}\,dt .
 \end{aligned}
\end{equation}
Here $A_\rho$ is the contribution of the normal derivative to the
Rayleigh quotient of the extension. Each $T_{\rho,\alpha}$ multiplies
the energy in the direction $E_\alpha$.

\begin{lemma}\label{odd-lem-weighted-comparison}
For every $u$ satisfying the hypotheses of
Theorem~\ref{odd-thm-extension-gap} and every weight $\rho$ as in
\eqref{odd-eq-weighted-coefficients},
\begin{equation}\label{odd-eq-weighted-comparison}
 3(n+3)\le A_\rho+
 \left(\max_\alpha T_{\rho,\alpha}\right)\mathcal R_N(u).
\end{equation}
\end{lemma}

\begin{proof}
Choose a smooth function $0\le\chi_\varepsilon\le1$ that vanishes
within distance $\varepsilon$ of either endpoint, equals one at
distance at least $2\varepsilon$ from both, and satisfies
$|\chi_\varepsilon'|\le C/\varepsilon$ with $C$ independent of
$\varepsilon$. The function
\[
 U_\varepsilon(\Phi(x,t))=\chi_\varepsilon(t)\rho(t)u(x)
\]
extends by zero to a smooth odd function on $S^{n+1}$. For each
ambient coordinate $y_j$, equations \eqref{odd-eq-orthogonality},
\eqref{odd-eq-normal-map} and \eqref{odd-eq-normal-metric} give
\[
 \int_{S^{n+1}}U_\varepsilon y_j\,dV
 =\int_{t_-}^{t_+}J\chi_\varepsilon\rho
 \left(\cos t\int_Nux_j\,dV_N+
       \sin t\int_Nu\nu_j\,dV_N\right)dt=0.
\]
Oddness eliminates degrees zero and two. Since the degree-$k$
spherical harmonics on $S^{n+1}(1)$ have eigenvalue $k(n+k)$,
the variational principle gives
\begin{equation}\label{odd-eq-degree-three}
 3(n+3)\int_{S^{n+1}}U_\varepsilon^2\,dV
 \le\int_{S^{n+1}}|\nabla U_\varepsilon|^2\,dV .
\end{equation}

Write $Z_\alpha$ for the orthogonal projection of $\nabla u$ onto
$E_\alpha$. The metric in \eqref{odd-eq-normal-metric} gives
\begin{equation}\label{odd-eq-directional-energy}
 |\nabla U_\varepsilon|^2\circ\Phi
 =| (\chi_\varepsilon\rho)'|^2u^2
 +\chi_\varepsilon^2\rho^2
       \sum_{\alpha=1}^4 k_\alpha^{-2}|Z_\alpha|^2.
\end{equation}
By \eqref{odd-eq-jacobian}, boundedness of $\rho$, and $\chi_\varepsilon'=0$ for $t\in [t_-+2\varepsilon,t_+-2\varepsilon]$, we have
\begin{equation}\label{odd-eq-cutoff-energy}
 \int_{t_-}^{t_+}J|\chi_\varepsilon'\rho|^2\,dt
 =O(\varepsilon^{b-1}+\varepsilon^{a-1})\longrightarrow0
 \qquad\text{as }\varepsilon\to0 .
\end{equation}
By Cauchy--Schwarz the mixed radial term in
\eqref{odd-eq-directional-energy} also tends to zero after integration. The
remaining terms in \eqref{odd-eq-directional-energy} converge by
dominated convergence, since $J$ and $Jk_\alpha^{-2}$ are integrable.
Passing to the limit in \eqref{odd-eq-degree-three} and dividing by
$M_\rho\int_Nu^2\,dV$ gives
\[
 3(n+3)\le A_\rho+
 \sum_{\alpha=1}^4 T_{\rho,\alpha}
       \frac{\int_N|Z_\alpha|^2\,dV}{\int_Nu^2\,dV}.
\]
Since $\sum_\alpha|Z_\alpha|^2=|\nabla u|^2$, this proves
\eqref{odd-eq-weighted-comparison}.
\end{proof}

\begin{proof}[Proof of Theorem~\ref{odd-thm-extension-gap}]
For $p,q>-1$, denote the beta integral by $I(p,q)$. The unweighted
coefficients can be expressed using integrals defined for all
$a,b\ge2$. Put
\begin{equation}\label{eq:quartic-extension-integrals}
 \begin{aligned}
 I(p,q)&=\int_0^{\pi/2}\sin^p v\cos^q v\,dv,\qquad G=I(a,b),\\
 K_\alpha&=\sin^2\theta_\alpha\int_0^{\pi/4}
        \frac{\sin^a(2s)\cos^b(2s)}
             {\sin^2(s+(\alpha-1)\pi/4)}\,ds,\qquad
 K=\max_{1\le\alpha\le4}K_\alpha .
 \end{aligned}
\end{equation}
Indeed, setting $s=\theta_1-t$ in \eqref{odd-eq-weighted-coefficients}
with $\rho=1$ gives
\begin{equation}\label{odd-eq-unweighted-coefficients}
 A_1=0,\qquad M_1=\frac{G}{2D},\qquad
 T_{1,\alpha}=\frac{2K_\alpha}{G}.
\end{equation}
Thus \eqref{odd-eq-weighted-comparison} gives the desired strict
bound $\mathcal R_N(u)>2n$ as soon as
\begin{equation}\label{odd-eq-unweighted-target}
 \frac KG<\frac{3(n+3)}{4n}=\frac34+\frac9{8m}.
\end{equation}

Suppose first that $a,b\ge3$. Put $c=\sqrt{b/m}$.
The half-angle identity and \eqref{odd-eq-minimal-angle} give
\[
 K_3=\frac{1+c}{2}\int_0^{\pi/2}\frac{\sin^a(v)\cos^b(v)}{1+\cos v}dv.
\]
For $0\le y\le1$ we have $(1+y)^{-1}\le1-y/2$ and $y\ge y^2$. Then
\[
 K_3\le \frac{1+c}{2}\bigl(G-I(a,b+2)/2\bigr).
\]
Integration by parts gives
\begin{equation}\label{eq:beta-rec}
I(a,b+2)=\frac{b+1}{a+1}I(a+2,b)=\frac{b+1}{m+2}G.
\end{equation}
It follows that
\[
 \frac{K_3}{G}\le\frac{(1+c)(2m+3-b)}{4(m+2)}<\frac34.
\]
For the strict inequality, use $b=mc^2$ to write
\[
 3(m+2)-(1+c)(2m+3-b)=m\bigl((1-c)^2+c^3\bigr)+3(1-c)>0 .
\]
The substitution $v\mapsto\pi/2-v$ exchanges $a,b$ and $K_3,K_2$,
so $K_2/G<3/4$ as well.

For $K_1$, substituting $v=2s$ and rationalizing $1-\cos v$ by $\sin^2 v=1-\cos^2 v$ yields
\[
 K_1=\frac{1-c}{2}\bigl(I(a-2,b)+I(a-2,b+1)\bigr).
\]
It follows from \eqref{eq:beta-rec} that $I(a-2,b)/G=m/(a-1)$ and $I(a-2,b+2)/G=(b+1)/(a-1)$.
Put $r=I(a-2,b+1)/I(a-2,b)$. The Cauchy--Schwarz inequality gives
\[
 r\le\left(\frac{I(a-2,b+2)}{I(a-2,b)}\right)^{1/2}
 =\sqrt{\frac{b+1}{m}} .
\]
Using $m(1-c)=a/(1+c)$, we obtain
\begin{align*}
 \frac{K_1}{G}
 &=\frac{a}{2(a-1)}\frac{1+r}{1+c}\\
 &\le\frac{a}{2(a-1)}
 \left(1+\frac1{(\sqrt{b+1}+\sqrt b)(\sqrt m+\sqrt b)}\right)
 \le\frac{a}{2(a-1)}\left(1+\frac1{4b}\right).
\end{align*}
For $a\ge4$ the last expression is at most $13/18<3/4$. For $a=3$
it is at most $3/4+3/(16b)<3/4+9/[8(b+3)]$. Finally,
$s\mapsto\pi/4-s$ exchanges $K_4(a,b)$ with $K_1(b,a)$. This
proves \eqref{odd-eq-unweighted-target} for all four directions
and hence $\mathcal R_N(u)>2n$ when $a,b\ge3$.

When a multiplicity equals two, the inverse metric factor
$k_\alpha^{-2}$ can absorb both powers with which $J$ vanishes at
the corresponding focal leaf. We compensate by choosing a weight
with a simple zero at each end. Interchanging the focal leaves if
necessary, take $a=2$, $b\ge2$ and $m=b+2$. Set
\begin{equation}\label{odd-eq-vanishing-weight}
 v=2(\theta_1-t),\qquad \rho(t)=\sin v\cos v .
\end{equation}
Since $\rho'(t)=-2(\cos^2v-\sin^2v)$, the change of variable in
\eqref{odd-eq-weighted-coefficients} gives
\[
 \begin{aligned}
 M_\rho&=\frac{1}{2D}I(a+2,b+2),\\
 A_\rho&=\frac{4\bigl(I(a,b+4)+I(a+4,b)-2I(a+2,b+2)\bigr)}
 {I(a+2,b+2)} .
 \end{aligned}
\]
The beta recurrence \eqref{eq:beta-rec} applied to the above gives
\begin{equation}\label{odd-eq-weighted-radial}
 A_\rho=4\left(\frac{b+3}{a+1}+\frac{a+3}{b+1}-2\right)
 =\frac{4b}{3}-4+\frac{20}{b+1}.
\end{equation}
By \eqref{odd-eq-weighted-comparison}, it suffices to prove each
$T_\alpha=T_{\rho,\alpha}<T$ with
\begin{equation}\label{odd-eq-H}
 T:=\frac{3(n+3)-A_\rho}{2n}
 =\frac76+\frac{47}{12m}-\frac5{m(m-1)}
 =\frac{14b^2+89b+15}{12(b+1)(b+2)} .
\end{equation}
For $m\ge4$, it follows that
\begin{equation}\label{odd-eq-H-lower}
 T\ge T_0:=\frac76+\frac9{4m}>0 .
\end{equation}

Write $c=\sqrt{b/m}$ and $z=\sqrt{2/m}$, so
$c\ge1/\sqrt2>2/3$ and $0<z\le1/\sqrt2<3/4$. The half-angle
identities express the four coefficients in
\eqref{odd-eq-weighted-coefficients} as
\begin{equation}\label{odd-eq-four-T}
 \begin{aligned}
 T_1&=(1-c)\mathbb E\frac{1}{1-\cos v},&
 T_3&=(1+c)\mathbb E\frac1{1+\cos v},\\
 T_4&=(1-z)\mathbb E\frac1{1-\sin v},&
 T_2&=(1+z)\mathbb E\frac1{1+\sin v},
 \end{aligned}
\end{equation}
where
\[
 \mathbb E f=\frac{1}{I(a+2,b+2)}
 \int_0^{\pi/2} f(v)\sin^{a+2}v\cos^{b+2}v\,dv .
\]
Rationalizing the denominator for $T_1$ and applying the same beta
recurrence \eqref{eq:beta-rec} and Cauchy--Schwarz estimate used for $K_1$ gives
\[
 T_1\le(1-c)\frac{m+4}{3}
       \left(1+\sqrt{\frac{b+3}{m+4}}\right)
 \le\frac{2(1-c)(m+4)}3
 <\frac45\left(1+\frac4m\right).
\]
The last step uses $1-c=2/[m(1+c)]$ and $c>2/3$. Thus $T_1<T_0\leq T$,
because
\[
 T_0-\frac45\left(1+\frac4m\right)
 =\frac{11}{30}-\frac{19}{20m}\ge\frac{31}{240}>0.
\]

The denominators for $T_2$ and $T_3$ in \eqref{odd-eq-four-T}
allow the bound $(1+y)^{-1}\le1-y^2/2$ for $0\le y\le1$. Since
$\mathbb E\sin^2v=5/(m+6)$ and $\mathbb E\cos^2v=(m+1)/(m+6)$,
we get
\[
 T_3\le(1+c)\left(1-\frac{m+1}{2(m+6)}\right)\le1+\frac5{m+6}.
\]
Subtracting this last bound from $T_0$ leaves
$(2m^2-21m+162)/[12m(m+6)]>0$, since the numerator has negative
discriminant $-855$. Likewise,
\[
 T_2\le(1+z)\left(1-\frac5{2(m+6)}\right)
 =\frac{(1+z)(4+7z^2)}{4(1+3z^2)} .
\]
Subtract the right-hand side from $T_0=7/6+9z^2/8$ and multiply by
$24(1+3z^2)$. The result satisfies
\[
 4-24z+69z^2-42z^3+81z^4
 >4-24z+\frac{75}{2}z^2>0.
\]
Here $z<3/4$ gives the first inequality, and the quadratic has
discriminant $-24$. Hence $T_2,T_3<T_0$.

It remains to compare $T_4$ with $T$. Interchanging sine and cosine
in the first estimate for $T_1$ yields
\[
 T_4\le U:=(1-z)\frac{m+4}{m-1}\left(1+\sqrt{\frac5{m+4}}\right)
 =\frac{(1-z)\bigl(1+2z^2+\sqrt{5/2}\,z\sqrt{1+2z^2}\bigr)}
       {1-z^2/2} .
\]
From \eqref{odd-eq-H},
$T(1-z^2/2)=7/6+11z^2/8-107z^4/48$. Subtracting
$(1-z)(1+2z^2)$ from each side of the desired inequality
$U(1-z^2/2)<T(1-z^2/2)$ reduces it to
\[
 \sqrt{5/2}\,z(1-z)\sqrt{1+2z^2}<P(z),\qquad
 P(z)=\frac16+z-\frac58z^2+2z^3-\frac{107}{48}z^4 .
\]
The bounds $\sqrt{5/2}<8/5$ and $\sqrt{1+2z^2}\le1+z^2$ give
\begin{align*}
 P(z)-\sqrt{5/2}\,z(1-z)\sqrt{1+2z^2}
 &>\frac16-\frac35z+\frac{39}{40}z^2
                +\frac25z^3-\frac{151}{240}z^4\\
 &\ge\frac16-\frac35z+\frac{159}{256}z^2>0.
\end{align*}
For the second inequality use $z^4\le9z^2/16$ and drop the
nonnegative cubic term. The last quadratic has discriminant
$-173/3200$. This proves $T_4<T$. By \eqref{odd-eq-H-lower} the
other three coefficients also lie strictly below $T$, and
\eqref{odd-eq-weighted-comparison} now gives
\[
 \mathcal R_N(u)\ge\frac{3(n+3)-A_\rho}{\max_\alpha T_\alpha}
 >\frac{3(n+3)-A_\rho}{T}=2n .
\]

To deduce the spectral assertion, use \eqref{odd-eq-minimal-angle}
to sum the squared principal curvatures. This gives the squared norm of the shape operator 
\[
 |S|^2=a\bigl(4\csc^2(2\theta_1)-2\bigr)
       +b\bigl(4\sec^2(2\theta_1)-2\bigr)=6m=3n.
\]
The position and normal identities for a minimal hypersurface give
\begin{equation}\label{odd-eq-quartic-vector-eigenvalues}
 \Delta x=nx,\qquad \Delta\nu=|S|^2\nu=3n\nu .
\end{equation}
Since the Laplacian preserves real functions, it suffices to consider
real eigenfunctions. If an odd eigenfunction has eigenvalue $0<\lambda\le2n$ with
$\lambda\ne n$, self-adjointness and
\eqref{odd-eq-quartic-vector-eigenvalues} give all the orthogonality
conditions in \eqref{odd-eq-orthogonality}. Its Rayleigh quotient
would then exceed $2n$. Thus $n$ is the only possible odd
eigenvalue in this interval, and the position coordinates attain it.
\end{proof}

\section{The even spectrum of OT--FKM hypersurfaces}
\label{sec:finite-core}

Let $P_0,\ldots,P_a$ be symmetric endomorphisms of $\R^{2l}$ satisfying
$P_iP_j+P_jP_i=2\delta_{ij}I$. Set $b=l-a-1$, $m=a+b=l-1$,
and $n=2m$. For $a,b\ge1$, the regular levels in $S^{2l-1}$ of
the Cartan--M\"unzner polynomial (\cite{FKM})
\begin{equation}\label{eq:FKM-polynomial}
 p_i(x)=x^{\mathsf T}P_ix,\qquad
 F(x)=|x|^4-2\sum_{i=0}^a p_i(x)^2
\end{equation}
are isoparametric hypersurfaces with $g=4$ and multiplicities $a,b,a,b$ in the order specified by this Clifford
presentation. The
unique minimal regular leaf $N^n$ is the connected level
\begin{equation}\label{eq:minimal-level}
 F|_N=\frac{b-a}{m},\qquad \sum_{i=0}^a p_i^2=\frac{a}{m}.
\end{equation}
Denote its position vector by $x$ and choose its unit normal $\nu$ by
\begin{equation}\label{eq:fkm-normal-parameters}
 r=\sqrt{a/m},\qquad s=\sqrt{b/m},\qquad P=\sum_{i=0}^a p_i(x)P_i,
 \qquad \nu=\frac{Px-r^2x}{rs}.
\end{equation}
Indeed, $P^2=r^2I$ by the Clifford relations and
$\langle Px,x\rangle=r^2$ by \eqref{eq:minimal-level}. Thus
$Px-r^2x$ has length $rs$ and points in the direction of the
negative spherical gradient of \eqref{eq:FKM-polynomial}. Both $x$ and $\nu$ are odd
under the antipodal involution. The shape operator $S=-d\nu$ has
$\tr S=0$ and $|S|^2=3n$. Consequently
\begin{equation}\label{eq:position-normal}
 \Delta x=nx,\qquad \Delta\nu=3n\nu.
\end{equation}

To apply the degree-four eigenvalue bound on the sphere, a normal
extension of an even function must be orthogonal to constants and
spherical harmonics of degree two. Along the normal geodesic
$y(t)=\cos t\,x+\sin t\,\nu$, a quadratic form $y^{\mathsf T}Ay$
is determined by three functions on $N$. For real symmetric $A$, put
\begin{equation}\label{eq:quadratic-normal-data}
 \begin{gathered}
 q_A=x^{\mathsf T}Ax,\qquad h_A=x^{\mathsf T}A\nu,\qquad
 t_A=\nu^{\mathsf T}A\nu,\\
 \mathcal W=\operatorname{span}_{\mathbb R}
    \{q_A,h_A,t_A:A=A^{\mathsf T}\}.
 \end{gathered}
\end{equation}
These functions are even. For $A=I$ they give $q_I=t_I=1$ and
$h_I=0$, so it suffices to compute the Laplacian on the functions
arising from trace-free matrices. On the symmetric matrices, equipped
with the inner product $\langle A,B\rangle=\tr(AB)$, define
\begin{equation}\label{eq:clifford-matrix-operators}
 \mathcal C(A)=\sum_{i=0}^aP_iAP_i,\qquad
 \mathcal D(A)=\sum_{i=0}^a\tr(AP_i)P_i.
\end{equation}
Both maps preserve the trace-free subspace. We shall use their
eigenspaces to bound the positive spectrum on $\mathcal W$ when $a,b\ge2$.
The following identities hold for every $a,b\ge1$.

\begin{proposition}\label{prop:quadratic-closure}
For every symmetric trace-free matrix $A$,
\begin{align}
 \Delta q_A={}&(2n+2)q_A+2t_A,\label{eq:Lq-closure}\\
 \Delta h_A={}&(4n+12)h_A+\frac{4r}{s}q_A
 +\frac{4(s^2-r^2)}{rs}t_A
 -\frac{4}{rs}q_{\mathcal C(A)}
 -\frac{2}{rs}q_{\mathcal D(A)},\label{eq:Lh-closure}\\
 \Delta t_A={}&\left(6n+18+\frac{8(s^2-r^2)^2}{r^2s^2}\right)t_A
 +\left(10-\frac8{s^2}\right)q_A
 +\frac{8-24r^2}{rs}h_A\notag\\
 &+\frac8{rs}h_{\mathcal C(A)}
 -\frac{8(s^2-r^2)}{r^2s^2}q_{\mathcal C(A)}
 +\frac4{s^2}q_{\mathcal D(A)}.\label{eq:Lt-closure}
\end{align}
In particular, $\Delta\mathcal W\subset\mathcal W$.
\end{proposition}

\begin{proof}
For trace-free $A$, the tangent projection
$I-xx^{\mathsf T}-\nu\nu^{\mathsf T}$ and the product rule
applied to \eqref{eq:position-normal} give
\begin{equation}\label{eq:quadratic-shape-traces}
 \begin{aligned}
 \Delta q_A&=(2n+2)q_A+2t_A,\\
 \Delta h_A&=4nh_A+2\tr(AS),\qquad
 \Delta t_A=6nt_A-2\tr(AS^2).
 \end{aligned}
\end{equation}
Here $S$ is extended by zero on $\operatorname{span}\{x,\nu\}$.
To compute the two remaining traces, let
$Q=\sum_i(P_ix)(P_ix)^{\mathsf T}$ and $L=P+2Q$. The vectors
$P_ix$ are orthonormal, hence $Q$ is the orthogonal projection onto
their span. Differentiating $Px=\sum_i p_iP_ix$ in the direction
$X\in T_xN$ gives $LX$. It follows from \eqref{eq:fkm-normal-parameters}
that $S=-T|_{T_xN}$, where $T=L/(rs)-(r/s)I$.
In particular, $T$ preserves the tangent space and its orthogonal
complement. From $Qx=Px$ and $Q\nu=(s/r)Px$, the matrix $T_\perp=T|_{\operatorname{span}_{\mathbb R}\{x,\nu\}}$ on the
plane spanned by the ordered orthonormal pair $(x,\nu)$ is
\begin{equation}\label{eq:fkm-normal-block}
 T_\perp=\begin{pmatrix}2r/s&3\\3&2(s^2-r^2)/(rs)\end{pmatrix}.
\end{equation}

It remains to subtract this two-dimensional block from the ambient
traces. Equations \eqref{eq:fkm-normal-parameters} and
\eqref{eq:clifford-matrix-operators} give
\[
 \tr(AL)=q_{\mathcal D(A)}+2q_{\mathcal C(A)}.
\]
To compute $\tr(AL^2)$, expand $L^2=P^2+2(PQ+QP)+4Q$.
The trace of $AP^2$ vanishes. Since $A,P,Q$ are symmetric and
$Q$ projects onto the span of the orthonormal vectors $P_i x$,
\[
 \tr(APQ)=\tr(AQP)=\sum_i\langle APP_i x,P_i x\rangle .
\]
Substituting
$PP_ix=2p_i x-P_iPx$ and $Px=r^2x+rs\nu$ in the mixed term gives
\[
 \tr(AL^2)=8r^2q_A+8rs\,h_A
            +4s^2q_{\mathcal C(A)}-4rs\,h_{\mathcal C(A)}.
\]
Subtracting the contribution of \eqref{eq:fkm-normal-block} from
the traces of $-AT$ and $AT^2$ gives
\begin{align}
 \operatorname{tr}(AS)
 ={}&\frac{2r}{s}q_A+\frac{2(s^2-r^2)}{rs}t_A+6h_A
 -\frac1{rs}\bigl(q_{\mathcal D(A)}+2q_{\mathcal C(A)}\bigr),
 \label{eq:traceS}\\
 \operatorname{tr}(AS^2)
 ={}&\left(\frac4{s^2}-5\right)q_A
 +\frac{12r^2-4}{rs}h_A
 -\left(9+\frac{4(s^2-r^2)^2}{r^2s^2}\right)t_A\notag\\
 &+\frac{4(s^2-r^2)}{r^2s^2}q_{\mathcal C(A)}
 -\frac4{rs}h_{\mathcal C(A)}
 -\frac2{s^2}q_{\mathcal D(A)}.\label{eq:traceS2}
\end{align}
Substituting \eqref{eq:traceS} and \eqref{eq:traceS2} into
\eqref{eq:quadratic-shape-traces} proves
\eqref{eq:Lq-closure}--\eqref{eq:Lt-closure} and the invariance of $\mathcal W$ in
\eqref{eq:quadratic-normal-data} under the Laplacian.
\end{proof}

Assume henceforth that $a,b\ge2$. We first locate the eigenvalues
on $\mathcal W$ and then estimate the Rayleigh quotient on its
even orthogonal complement.

Conjugation by each $P_i$ is a self-adjoint involution on the
symmetric trace-free matrices. These involutions commute because
$P_iP_j=-P_jP_i$ for $i\ne j$. By \eqref{eq:clifford-matrix-operators}
the eigenvalues of their sum $\mathcal C$ have the form
$\kappa=a+1-2j$, $0\le j\le a+1$. Let
$\mathcal P=\operatorname{span}\{P_0,\ldots,P_a\}$. The Clifford
relations and $\tr(P_iP_j)=(2m+2)\delta_{ij}$ give
\[
 \mathcal C|_{\mathcal P}=(1-a)I,\qquad
 \mathcal D|_{\mathcal P}=(2m+2)I,\qquad
 \ker\mathcal D=\mathcal P^\perp
\]
within the trace-free space. In particular $\mathcal P^\perp$
is $\mathcal C$-invariant.

For $A=P_i$, formula \eqref{eq:fkm-normal-parameters} gives
\[
q_{P_i}=p_i,\quad h_{P_i}=\frac{s}{r}q_{P_i},\quad t_{P_i}=-q_{P_i}.
\]
Thus $\mathcal W_{\mathcal P}=\operatorname{span}_{\mathbb R}
    \{q_A,h_A,t_A:A\in \mathcal P\}=\operatorname{span}_{\mathbb R}
    \{p_0,\ldots,p_a\}\subset \mathcal W$, and \eqref{eq:Lq-closure} gives
\begin{equation}\label{eq:Clifford-eigenfunctions}
 \Delta p_i=2n p_i=4m p_i, \quad  \Delta|_{\mathcal W_{\mathcal P}}=4mI.
\end{equation}
These eigenfunctions were obtained by Solomon \cite{Solomon}. To
see that every $p_i$ is nonconstant, observe that the circles
\[
 S^1_{ij}=\{\cos\theta\,I+\sin\theta\,P_iP_j:\theta\in\mathbb R\},
 \qquad i\ne j,
\]
preserve $F$. On the vector $p(x)=(p_0(x),\ldots,p_a(x))$ they
induce all rotations in the $(i,j)$-plane. The image $p(N)$ is nonempty,
rotation-invariant, and contained in the sphere of radius $r$ by
\eqref{eq:minimal-level}. It is therefore the entire sphere, so each $p_i$ is nonconstant.

For a symmetric trace-free $A\in\mathcal P^\perp$ satisfying
$\mathcal C(A)=\kappa A$, define the linear map
\begin{equation}\label{eq:fkm-coefficient-map}
 \Phi_A:\mathbb R^3\longrightarrow \mathcal W\subset C^\infty(N),\qquad
 \Phi_A(c)=c_1q_A+c_2rs\,h_A+c_3t_A.
\end{equation}
Since $\mathcal D(A)=0$, equations
\eqref{eq:Lq-closure}--\eqref{eq:Lt-closure} give
$\Delta\Phi_A=\Phi_A\circ B_\kappa$ with
\begin{equation}\label{eq:fkm-coefficient-matrix}
 B_\kappa=\begin{pmatrix}
 4m+2 &4(a/m-\kappa)&10-8m/b-8m(b-a)\kappa/(ab)\\
 0&8m+12&8m((1+\kappa)m-3a)/(ab)\\
 2&4(b-a)/m&12m+18+8(a-b)^2/(ab)
 \end{pmatrix}.
\end{equation}
Column $j$ of \eqref{eq:fkm-coefficient-matrix} gives the image of
the $j$th generating function in \eqref{eq:fkm-coefficient-map}.
The intertwining identity makes $\ker\Phi_A$ invariant under
$B_\kappa$. Thus $\Delta$ on $\operatorname{im}\Phi_A$ is the
induced operator on $\mathbb R^3/\ker\Phi_A$, even when the three
functions satisfy linear relations. Choose an eigenbasis $\{A_k\}$ of
$\mathcal C|_{\mathcal P^\perp}$, with eigenvalues $\kappa_k$.
By \eqref{eq:Clifford-eigenfunctions}--\eqref{eq:fkm-coefficient-matrix}
the map
\begin{equation*}
 \begin{aligned}
 \R\oplus\mathcal W_{\mathcal P}\oplus\bigoplus_k\R^3
 &\longrightarrow\mathcal W,\\
 (c,w,(v_k)_k)&\longmapsto c+w+\sum_k\Phi_{A_k}(v_k)
 \end{aligned}
\end{equation*}
is onto and intertwines $0\oplus 4mI\oplus\bigoplus_k B_{\kappa_k}$
with $\Delta|_{\mathcal W}$. Its kernel is invariant. Passing to the
quotient can remove eigenvalues or reduce their algebraic
multiplicities. Thus every eigenvalue on $\mathcal W$ other than
$0$ and $4m$ occurs in at least one matrix $B_{\kappa_k}$.
No independence of the images of different $\Phi_{A_k}$ is needed.

\begin{proposition}\label{thm:finite-gap}
For a minimal OT--FKM hypersurface with $a,b\ge2$, the space
$\mathcal W$ in \eqref{eq:quadratic-normal-data} is invariant and
\[
 \Spec(\Delta|_{\mathcal W})\subset\{0\}\cup[2n,\infty).
\]
Its zero eigenspace consists of the constants.
\end{proposition}

\begin{proof}
For every nonzero symmetric trace-free $A\perp\mathcal P$ with
$\mathcal C(A)=\kappa A$, we claim that
\begin{equation}\label{eq:kappa-bound}
                         -a-1\le\kappa\le b+2.
\end{equation}
The lower bound is immediate. If $b\ge a-1$, the upper
bound also follows from $\kappa\le a+1$.
For $b<a-1$, we use the Clifford-module dimension condition
\[
 a+b+1=k\delta(a),\qquad k\in\mathbb N,
\]
and the table \cite[Sections 3.3--3.5]{FKM}
\[
 \delta(1),\ldots,\delta(8)=1,2,4,4,8,8,8,8,
 \qquad \delta(a+8)=16\delta(a).
\]
For $a,b\ge2$, this gives $a+3\le k\delta(a)<2a$. For
$2\le a\le9$ the table allows just $(a,b)=(5,2)$ and $(9,6)$.
For $10\le a\le17$ it gives $\delta(a)\ge2a$, and periodicity
propagates this inequality to every $a\ge10$.

In these two cases, the only values that could violate the upper bound are
$\kappa=6$ and $\kappa=10$, respectively, since $\kappa\equiv a+1\equiv0\pmod2$. Both equal $a+1$,
which forces $P_iAP_i=A$ for every $i$.
The corresponding real Clifford modules have dimensions
$16=2\delta(5)$ and $32=2\delta(9)$, respectively, the smallest
possible nonzero dimensions. They are therefore irreducible.
If a real symmetric $A$ commutes with every generator, each of its
eigenspaces is a Clifford submodule. Thus $A$ is scalar, and its
vanishing trace forces $A=0$. These two blocks are absent, and
\eqref{eq:kappa-bound} follows.

To exclude a real eigenvalue $4m-z$ of $B_\kappa$ with $z>0$,
expand
\begin{align}
 {}&\det\bigl(B_\kappa-(4m-z)I\bigr)
 =z^3+A_2z^2+A_1z+A_0,\label{eq:positive-certificate}\\
{}& A_2=\frac{4m(3ab+2a+2b)}{ab},\notag\\
{}& A_1=\frac{16m}{ab}
 \bigl(2a^2b+2ab^2+2a^2+8ab+2b^2
       +(a-b)\kappa+4a+5b\bigr),\notag\\
{}& A_0=\frac{64m^2}{ab}(a+\kappa+1)(b-\kappa+2).\notag
\end{align}
We have $A_2>0$, and \eqref{eq:kappa-bound} gives $A_0\ge0$.
For $A_1$, the inequalities $|a-b|\le a+b$ and
$|\kappa|\le a+1$ bound the expression in parentheses from below
by
\[
 2ab(a+b)+a^2+7ab+2b^2+3a+4b>0.
\]
The right side of \eqref{eq:positive-certificate} is positive for
$z>0$. Thus the matrices in \eqref{eq:fkm-coefficient-matrix} have
no real eigenvalue below $4m=2n$. The surjection onto $\mathcal W$
proves the claimed inclusion, since $\Delta|_{\mathcal W}$ is
self-adjoint. Connectedness of $N$ identifies the zero eigenspace.
\end{proof}

The estimate on the complement $\mathcal{W}^{\perp}$ uses only the normal geodesics of a
quartic isoparametric foliation. Accordingly, let $N$ now be any
minimal quartic regular leaf with multiplicities $a,b\ge2$, and
define $\mathcal W$ by \eqref{eq:quadratic-normal-data}. A reversal
of the normal changes the sign of $h_A$ and leaves the space
$\mathcal W$ unchanged. Let $G,K_\alpha,K$ be the unweighted
integrals in \eqref{eq:quartic-extension-integrals}.

\begin{proposition}\label{prop:extension}
Every nonzero smooth even function $u\perp\mathcal W$ satisfies
\[
 \mathcal R_N(u)\ge\frac{2(n+4)G}{K}
 >\frac{2n(n+4)}{n+2}>2n.
\]
If $a,b\ge3$, then $K<G$ and, in particular,
$\mathcal R_N(u)>2(n+4)$.
\end{proposition}

\begin{proof}
It suffices to consider real-valued $u$. The complex-valued case
follows by applying the estimate to its real and imaginary parts.
Choose the orientation and normal coordinates $\Phi(x,t)$ of
\eqref{odd-eq-normal-map}. Their metric and Jacobian are given
by \eqref{odd-eq-normal-metric}--\eqref{odd-eq-jacobian}.
With the cutoff used in the proof of
Lemma~\ref{odd-lem-weighted-comparison}, set
\[
 U_\varepsilon(\Phi(x,t))=\chi_\varepsilon(t)u(x)
\]
and extend by zero near the focal leaves. This gives a smooth even
function on the sphere.

For a symmetric matrix $A$, write $Q_A(y)=y^{\mathsf T}Ay$.
Along a normal geodesic,
\begin{equation}\label{eq:quadratic-normal-expansion}
 Q_A(\Phi(x,t))
 =\cos^2t\,q_A(x)+2\sin t\cos t\,h_A(x)+\sin^2t\,t_A(x).
\end{equation}
For each fixed $t$, equation \eqref{eq:quadratic-normal-expansion}
and $u\perp\mathcal W$ imply $\int_N u(x)Q_A(\Phi(x,t))\,dV_N=0$.
Since the Jacobian depends only on $t$, integration in $t$ gives
$\int_{S^{n+1}}U_\varepsilon Q_A=0$.
Taking $A=I$ gives orthogonality to the constants, while trace-free
$A$ gives all degree-two spherical harmonics. Evenness eliminates
degrees one and three. Thus $U_\varepsilon$ is orthogonal to spherical harmonics of degree less than four. The degree-four spherical eigenvalue therefore
yields
\[
 4(n+4)\int_{S^{n+1}}U_\varepsilon^2
 \le\int_{S^{n+1}}|\nabla U_\varepsilon|^2.
\]

Write $\nabla u=\sum_\alpha Z_\alpha$ with $Z_\alpha\in E_\alpha$.
With $\rho=1$, the energy identity \eqref{odd-eq-directional-energy}
and the cutoff estimate \eqref{odd-eq-cutoff-energy} give
\[
 \|U_\varepsilon\|_2^2\longrightarrow\frac{G}{2D}\|u\|_2^2,
 \qquad
 \|\nabla U_\varepsilon\|_2^2\longrightarrow
       \frac1D\sum_\alpha K_\alpha\|Z_\alpha\|_2^2.
\]
The radial cutoff energy is $O(\varepsilon^{a-1}+\varepsilon^{b-1})$, and the
tangential integrands have endpoint orders at worst $a-2$ and $b-2$.
The constants here are $M_1=G/(2D)$ and
$M_1T_{1,\alpha}=K_\alpha/D$ by \eqref{odd-eq-unweighted-coefficients}.
Passing to the limit gives
\begin{equation}\label{eq:even-energy-comparison}
   4(n+4)\le
 \frac{2\sum_\alpha K_\alpha\|Z_\alpha\|_2^2}{G\|u\|_2^2}
 \le\frac{2K}{G}\mathcal R_N(u).
\end{equation}

It remains to bound $K/G$, including the endpoint cases $a=2$ or
$b=2$. Use the beta integrals in \eqref{eq:quartic-extension-integrals}.
For $\alpha=2,3$, the denominator in the defining integral for
$K_\alpha$ is greater than $1/2$ in the interior. Hence
\[
 K_\alpha<2\sin^2\theta_\alpha
 \int_0^{\pi/4}\sin^a2s\cos^b2s\,ds
 =\sin^2\theta_\alpha\,G\le G.
\]
For the first distribution, substitution of $v=2s$ and
rationalization of $1-\cos v$ give
\[
 K_1=\sin^2\theta_1\{I(a-2,b)+I(a-2,b+1)\}.
\]
The beta recurrence \eqref{eq:beta-rec} and $I(a-2,b+1)<I(a-2,b)$ imply
\[
 \frac{K_1}{G}
 <\frac{2m\sin^2\theta_1}{a-1}
 =\frac{m(1-c)}{a-1}
 =\frac{a}{(a-1)(1+c)},\qquad c=\sqrt{b/m}.
\]
If $a\ge3$, then $b(a-1)^2-(a+b)=a(b(a-2)-1)>0$,
so $c>1/(a-1)$ and $K_1/G<1$. If $a=2$, then $m\ge4$ and
$c\ge1/\sqrt2$, giving
\[
 \frac{K_1}{G}<\frac2{1+c}
 =1+\frac2{m(1+c)^2}<1+\frac1m.
\]
The substitution $s\mapsto\pi/4-s$ exchanges $K_4(a,b)$ with
$K_1(b,a)$. Thus
\[
 \frac KG<1+\frac1m=\frac{n+2}{n}
\]
for all $a,b\ge2$, and $K/G<1$ when both multiplicities are at
least three. Combining these bounds with the energy comparison \eqref{eq:even-energy-comparison}
proves the proposition.
\end{proof}

\begin{theorem}\label{thm:even-fkm-interior}
On the minimal regular leaf $N^n$ of an OT--FKM family with both
multiplicities at least two, the first positive even eigenvalue is $2n$.
\end{theorem}

\begin{proof}
Proposition~\ref{thm:finite-gap} shows that $\mathcal W$ is
invariant and has no spectral value in $(0,2n)$. Self-adjointness
also makes $\mathcal W^\perp$ invariant. An even eigenfunction $u$
with $0<\lambda<2n$ would therefore lie in $\mathcal W^\perp$.
The bound in Proposition~\ref{prop:extension} would then give
\[
 \lambda=\mathcal R_N(u)>
          \frac{2n(n+4)}{n+2}>2n,
\]
a contradiction. By \eqref{eq:Clifford-eigenfunctions}, the
nonconstant even functions $p_i$ attain $2n$.
\end{proof}

\section{The multiplicity-one family}
\label{sec:one-spectrum}

Put $a=1$, $b=m-1$ and $n=2m$. Near the focal leaf of
multiplicity one, the Jacobian in \eqref{odd-eq-jacobian} vanishes
like the distance $d$ to the leaf. The inverse metric in the
collapsing direction grows like $d^{-2}$. Thus the unweighted
energy integral diverges logarithmically.

We make the extension decay near the focal leaves. A single
choice of weight for each $m$ works for both parities. We can
then use the matrices of Section~\ref{sec:finite-core} to find
the even eigenspace at $4m$.

\begin{theorem}\label{thm:one-spectrum}
Let $N^{2m}\subset S^{2m+1}(1)$ be the minimal isoparametric
hypersurface with four principal curvatures and multiplicities
$(1,m-1)$, where $m\ge2$. Then
\[
 \Spec(\Delta_N)\cap[0,4m]=\{0,2m,4m\}.
\]
The $2m$-eigenspace consists of the restrictions of linear functions
and is odd. The $4m$-eigenspace is even. Their respective dimensions are
\[
 2m+2 \qquad\text{and}\qquad 2+\binom{m+1}{2}.
\]
\end{theorem}

The first task is to exclude low eigenfunctions orthogonal to
the data used in Sections~\ref{odd-sec-extension} and
\ref{sec:finite-core}. We use the normal coordinates
\eqref{odd-eq-minimal-angle}--\eqref{odd-eq-jacobian}, valid for
all positive multiplicities. Reversing the normal changes only
the sign of $h_A$ in \eqref{eq:quadratic-normal-data}, so the
space $\mathcal W$ is unchanged.

\begin{lemma}\label{lem:one-comparison}
Let $w$ be a nonzero smooth real function on $N$. If $w$ is odd
and orthogonal to all components of $x$ and $\nu$, or if $w$ is
even and orthogonal to $\mathcal W$, then $\mathcal R_N(w)>2n$.
\end{lemma}

\begin{proof}
Set $v=2(\theta_1-t)$ and take
\[
 \rho(t)=
 \begin{cases}
  \sqrt{\sin v\cos v},&m\ge3,\\
  \sin v\cos v,&m=2.
 \end{cases}
\]
Although the square root has an unbounded derivative at each
endpoint, the cutoff $\chi_\varepsilon$ of
Lemma~\ref{odd-lem-weighted-comparison} makes
$U_\varepsilon(\Phi(x,t))=\chi_\varepsilon(t)\rho(t)w(x)$
smooth when extended by zero near the focal leaves.
At distance $d$ from an endpoint of multiplicity
$k\ge1$ we have
\[
 J=O(d^k),\qquad \rho^2=O(d),\qquad
 |\rho'|^2=O(d^{-1}),\qquad k_\alpha^{-2}=O(d^{-2}).
\]
Thus $J|\rho'|^2$ and $J\rho^2k_\alpha^{-2}$ are $O(d^{k-1})$.
The contribution of $J|\chi_\varepsilon'\rho|^2$ at this end is
$O(\varepsilon^{-2}\int_\varepsilon^{2\varepsilon}\tau^{k+1}\,d\tau)
=O(\varepsilon^k)$. The mixed term tends to zero by Cauchy--Schwarz,
and the remaining terms in \eqref{odd-eq-directional-energy}
converge by dominated convergence.

For odd $w$, the two sets of moments eliminate the linear harmonics
as in Lemma~\ref{odd-lem-weighted-comparison}. For even $w$, the
identity \eqref{eq:quadratic-normal-expansion} eliminates constants
and degree two at each fixed $t$, as in Proposition~\ref{prop:extension}.
Parity eliminates the remaining lower degrees in each case. Passing
to the limit in the spherical energy inequality therefore gives
\[
 \begin{cases}
  3(n+3),&w\text{ odd},\\
  4(n+4),&w\text{ even}
 \end{cases}
 \ \le\ A_\rho+\bigl(\max_\alpha T_\alpha\bigr)\mathcal R_N(w),
 \qquad T_\alpha=T_{\rho,\alpha},
\]
with the coefficients of \eqref{odd-eq-weighted-coefficients}.
Since $3(n+3)<4(n+4)$, the odd case gives the more restrictive
bound. For both parities it suffices to prove
\begin{equation}\label{eq:one-target}
 \max_\alpha T_\alpha < \frac{3(n+3)-A_\rho}{2n}.
\end{equation}

Suppose first that $m\ge3$. With the square root weight the
probability measure $J\rho^2\,dt/M_\rho$ has density proportional to
$\sin^{a+1}v\cos^{b+1}v$ in the variable $v\in(0,\pi/2)$. Write
$\mathbb E$ for expectation. Since $(\rho'/\rho)^2=\csc^2v+\sec^2v-4$, the beta
recurrence \eqref{eq:beta-rec} gives
\[
 A_\rho=\frac{m(m+2)}{ab}-4=m-1+\frac3{m-1}\le m+1 .
\]
Consequently the right side of \eqref{eq:one-target} is at least
$y+1/4$, where $y=1+2/m$.

We keep $a,b$ in the formulas so that the two ends can be treated
together. Put $X=\cos v$ and $c=\sqrt{b/m}$. The half-angle
identities in \eqref{odd-eq-principal-scale} give
\[
 T_1=(1-c)\mathbb E\frac1{1-X},\qquad
 T_3=(1+c)\mathbb E\frac1{1+X}.
\]
Writing the two fractions over the common denominator $1-X^2$
reduces their comparison to a bound on the mean of $X$. Let
$\mathbb E_*$ denote expectation for the density obtained by
dividing by $1-X^2$ and normalizing. It is proportional to
$\sin^{a-1}v\cos^{b+1}v$. Thus
\[
 \mathbb E\frac1{1-X^2}=\frac{m+2}{a},\qquad
 \mathbb E_*X^{-2}=\frac mb,\qquad
 \mathbb E_*X^2=\frac{b+2}{m+2}.
\]
Jensen's inequality gives $\mathbb E_*X\ge c$, so
$T_1-T_3=2(m+2)(\mathbb E_*X-c)/a\ge0$. For the larger coefficient $T_1$
we use Cauchy--Schwarz and $1-c=a/[m(1+c)]$ to obtain
\begin{align*}
 T_1&=\frac{y}{1+c}(1+\mathbb E_*X)
 \le y+\frac{\sqrt{(b+2)y}-y\sqrt b}{\sqrt m+\sqrt b}\\
 &\le y+\frac{\sqrt{3y}-y}{\sqrt m+1}
 <y+\frac{1-1/m}{\sqrt m+1}
 =y+\frac{\sqrt m-1}{m}\le y+\frac14 .
\end{align*}
Indeed, for fixed $m$ the numerator $\sqrt{(b+2)y}-y\sqrt b$
decreases on $[1,m]$ to zero. The strict inequality follows from
$\sqrt{3y}<(3+y)/2$, and the last one from $(\sqrt m-2)^2\ge0$.
Replacing $v$ by $\pi/2-v$ interchanges $a,b$ and takes
$(T_1,T_3)$ to $(T_4,T_2)$. The same bound proves
\eqref{eq:one-target} for all four coefficients.

When $m=2$, both multiplicities are one. With the weight
$\rho=\sin v\cos v$ we can evaluate all four coefficients
directly. The density is proportional
to $\sin^3v\cos^3v$, and
$\rho'/\rho=-2(\cot v-\tan v)$ gives $A_\rho=8$.
In this case $\mathbb E(1-X^2)^{-1}=3$ and
$\mathbb E_*X=4/5$, since the modified density is proportional to
$\sin v\cos^3v$. Hence
\[
 T_1=T_4=\frac{27}{5}(1-1/\sqrt2),\qquad
 T_3=T_2=\frac35(1+1/\sqrt2).
\]
Both are less than $(3(n+3)-A_\rho)/(2n)=13/8$.
\end{proof}

\begin{proof}[Proof of Theorem~\ref{thm:one-spectrum}]
We choose coordinates in which the circle acts by a change of
phase. By the quartic classification in Section~\ref{sec:prelim}
and the congruences in \cite[Section 6.5]{FKM}, we may use two
Clifford generators. In the splitting
$\R^{2m+2}=\R^{m+1}\oplus\R^{m+1}$ take
\[
 P_0=\begin{pmatrix}I&0\\0&-I\end{pmatrix},\qquad
 P_1=\begin{pmatrix}0&I\\I&0\end{pmatrix}.
\]
Write the position vector $x=(u,v)$ as $z=u+iv\in\mathbb C^{m+1}$.
Then $p_0+ip_1=z^{\mathsf T}z$ and
$|z^{\mathsf T}z|=m^{-1/2}$ by \eqref{eq:minimal-level}.
Multiplying by a phase makes $z^{\mathsf T}z$ positive, so the
real and imaginary parts of the resulting vector are orthogonal.
It follows that the points of $N$ are precisely
\begin{equation}\label{eq:one-parameters}
 z=e^{i\theta}(\alpha e+i\beta f),\qquad
 \alpha^2=\frac{1+m^{-1/2}}2,\qquad
 \beta^2=\frac{1-m^{-1/2}}2,
\end{equation}
where $\alpha,\beta>0$ and $(e,f)$ ranges over the ordered
orthonormal pairs in $\R^{m+1}$. This describes the orbit of
$\mathrm{SO}(m+1)\times\mathrm{SO}(2)$ acting by
$z\mapsto e^{i\theta}gz$.

Let $w$ be an odd eigenfunction with eigenvalue $\lambda\leq2n$.
By \eqref{eq:position-normal}, $w$ is orthogonal to the normal
coordinates, whose eigenvalue is $3n$. Subtract the projection
$w_1$ of $w$ onto the position coordinates, whose eigenvalue is $n$.
If the remainder $w-w_1$ is nonzero, it is an eigenfunction of the same
eigenvalue $\lambda$ as $w$ since either $\lambda=n$ or $w_1=0$ (eigenfunctions of different eigenvalues are orthogonal), contradicting Lemma~\ref{lem:one-comparison}
applied to its real or imaginary part. Thus $w=w_1$ is a linear function.

The $2m+2$ real coordinates of $(u,v)$ are independent.
Indeed, at $\theta=0$ in
\eqref{eq:one-parameters}, changing the sign of $f$ separates the
two terms of any linear relation, and each of $e,f$ ranges over
the unit sphere.

For an even eigenfunction we project onto $\mathcal W$ instead.
By Proposition~\ref{prop:quadratic-closure} this space is
$\Delta_N$-invariant also for $a=1$. The component in
$\mathcal W^\perp$, if nonzero, is therefore a smooth
eigenfunction of the same eigenvalue. Lemma~\ref{lem:one-comparison}
again forces it to vanish for eigenvalues at most $2n$.

On $\mathcal P=\operatorname{span}\{P_0,P_1\}$ the calculation
leading to \eqref{eq:Clifford-eigenfunctions} gives
$h_{P_i}=(s/r)p_i$, $t_{P_i}=-p_i$ and $\Delta p_i=4mp_i$.
On $\mathcal P^\perp$ in the trace-free symmetric matrices,
$\mathcal D=0$ and $\mathcal C$ is the sum of the two commuting
involutions $A\mapsto P_iAP_i$. Its possible eigenvalues are
$-2,0,2$. The coefficient map \eqref{eq:fkm-coefficient-map} and
matrix \eqref{eq:fkm-coefficient-matrix} still apply, since their
derivation uses only the closure formulas.

For $\kappa=0,2$ the coefficients in \eqref{eq:positive-certificate}
are all strictly positive. Indeed $a=1$, $b=m-1\ge1$ give
$a+\kappa+1>0$ and $b-\kappa+2>0$, and the lower bound for
$A_1$ in the proof of Proposition~\ref{thm:finite-gap} uses only
$|\kappa|\le a+1$ and $a,b>0$. Thus these matrices have no real eigenvalue
at or below $4m$. The same holds for the induced operators on
their images under \eqref{eq:fkm-coefficient-map}.

This leaves $\kappa=-2$. Both involutions then act by $-1$.
A symmetric matrix
anticommutes with both generators precisely when it has the form
\[
 A=\begin{pmatrix}0&B\\-B&0\end{pmatrix},
 \qquad B^{\mathsf T}=-B,\qquad q_A=2u^{\mathsf T}Bv .
\]
Since $AP=-PA$ and $P^2=r^2I$, substitution in
\eqref{eq:fkm-normal-parameters} gives $h_A=-(r/s)q_A$ and
$t_A=-q_A$. Hence \eqref{eq:Lq-closure} gives, componentwise,
\begin{equation}\label{eq:one-exterior}
 \Delta_N(u\wedge v)=4m(u\wedge v).
\end{equation}
Together with the constants, the invariant spaces just considered
span $\mathcal W$. By self-adjointness, the only positive
eigenspace through $4m$ in $\mathcal W$ is therefore spanned by
$p_0,p_1$ and the components of $u\wedge v$.

The phase in \eqref{eq:one-parameters} separates the two kinds
of eigenfunctions. Indeed,
\[
 p_0+ip_1=m^{-1/2}e^{2i\theta},\qquad
 u\wedge v=\alpha\beta\,e\wedge f .
\]
As $\theta$ varies, $(p_0,p_1)$ traces a circle while $u\wedge v$
stays fixed. In any linear relation the coefficients of $p_0,p_1$
must therefore vanish. Taking $e,f$ to be distinct coordinate
vectors in turn shows that the $\binom{m+1}{2}$ components of
$u\wedge v$ are independent. This proves the multiplicity at $4m$.

More explicitly, let $V=\mathbb C^{m+1}$ be the complexified standard
representation of $\mathrm{SO}(m+1)$ and write $V_j$ for $V$ with
the circle acting by $e^{ij\theta}$. Use the same subscript for
other representations. The coordinate descriptions give
\begin{equation}\label{eq:one-eigenspaces}
 \mathcal E_{2m}(N)\cong V_1\oplus V_{-1},\qquad
 \mathcal E_{4m}(N)\cong
 (\Lambda^2 V)_0\oplus\mathbb C_2\oplus\mathbb C_{-2},
\end{equation}
where $\mathrm{SO}(m+1)$ acts trivially on the two complex lines.
This description includes the splitting of $\Lambda^2V$ into
self-dual and anti-self-dual summands when $m=3$. Rotation by
$\pi$ gives the asserted antipodal parities.
\end{proof}

\section{The exceptional \texorpdfstring{$(4,5)$}{(4,5)} family and its Hopf quotients}
\label{exc-section}\label{sec:second-cp9}\label{sec:exceptional}

The exceptional quartic family in $S^{19}$ has two Hopf
projections. On the minimal leaf $N^{18}$ the first positive
even eigenvalue is $36$. Eight independent eigenfunctions at
$36$ descend to one quotient, but none descends to the other.
We therefore need the next even eigenvalue as well. We shall
find both eigenspaces on $N$ and then determine which functions
each circle fixes.

Let $G=\mathrm U(5)$ act on $V=\mathbb C^5$ and on $U=\Lambda^2V$.
We give $U$ the Hermitian product for which the $e_{ij}=e_i\wedge e_j$,
$i<j$, form an orthonormal basis. The action on $U$ is the isotropy representation
of $\mathrm{SO}(10)/\mathrm U(5)$ in
Proposition~\ref{prop:complete-projective-list}. Put $u=e_{12}$ and
$v=e_{34}$. The unitary normal form of a complex skew-symmetric
matrix gives representatives
\[
 x_t=\cos t\,u+\sin t\,v,\qquad 0<t<\pi/4,
\]
for the principal orbits. The curve $x_t$ is a unit-speed normal
geodesic. Indeed, the infinitesimal action on $U$ is
\begin{equation}\label{eq:d-rho}
 \rho(X)(w_1\wedge w_2)=Xw_1\wedge w_2+w_1\wedge Xw_2,
 \qquad X\in\mathfrak u(5).
\end{equation}
The $u,v$ coefficients of $\rho(X)x_t$ are purely imaginary,
so $\rho(X)x_t$ is orthogonal to $x_t'$ for the real inner product.

The orbit volume is proportional to $\sin^5(2t)\cos^4(2t)$, as
verified in \eqref{eq:d-metric-determinant} below. Since the mean
curvature is constant on each orbit, the minimal orbit occurs where
$5\cot(2t)-4\tan(2t)=0$. Thus its point on the section and its unit
normal in the direction of increasing $t$ are given by
\begin{equation}\label{eq:d-orbit}
 N=G\cdot x,\qquad x=ru+sv,\qquad \nu_x=-su+rv,\qquad
 r=\sqrt{5/6},\quad s=\sqrt{1/6}.
\end{equation}

To describe functions on this orbit we need the subgroup fixing
$x$. The skew-symmetric matrix $Z$ representing $x$ transforms by
$Z\mapsto gZg^{\mathsf T}$. A stabilizing $g$ commutes with $ZZ^*$,
whose three eigenspaces are the coordinate blocks of sizes $2,2,1$.
On each two-plane $g$ must have determinant one to fix the
corresponding exterior product. Hence the full stabilizer is
\begin{equation}\label{eq:d-stabilizer}
 K=\{\operatorname{diag}(A,B,c):A,B\in\mathrm{SU}(2),\
 c\in\mathrm U(1)\},\qquad N=G/K .
\end{equation}
It fixes $\nu_x$, so $\nu(gx)=g\nu_x$ defines a unit normal on $N$.
Since $iI_5$ acts by $-I_U$, we have $\nu(-z)=-\nu(z)$.

The cutoff $75/2$ in the next proposition includes the two
eigenvalues we need and lies below the bound on $\mathcal W^\perp$
in Proposition~\ref{prop:extension} for even functions.

\begin{proposition}\label{exc-even}
Put $\lambda_-=(306-6\sqrt{401})/5$. The even spectrum satisfies
\begin{equation}\label{eq:d-even-low}
 \Spec(\Delta|_{L^2_+(N)})\cap[0,75/2]=\{0,36,\lambda_-\},
 \qquad 36<\lambda_-<75/2 .
\end{equation}
As complex $G$-modules the two positive eigenspaces in this range are
\[
 \mathcal E_{36}^+(N)\cong\Lambda^4 V\oplus\overline{\Lambda^4 V},
 \qquad
 \mathcal E_{\lambda_-}^+(N)\cong\mathfrak{sl}(V),
\]
where $G$ acts on $\mathfrak{sl}(V)$ by conjugation.
Their real multiplicities are ten and twenty-four, respectively.
\end{proposition}

\begin{proof}
The estimate in Proposition~\ref{prop:extension} controls even
functions orthogonal to $\mathcal W$ in \eqref{eq:quadratic-normal-data}.
To apply it we enlarge $\mathcal W$ to a space preserved by $\Delta$.
Since $\Delta$ commutes with $G$, it can only mix copies of the
same irreducible representation. We include all copies in $L^2(N)$
of the representations carried by ambient quadratic forms.

Let $U_{\mathbb R}$
denote the underlying real vector space of $U$.
Using the Hermitian metric to identify $\overline U$ with $U^*$ gives
\[
 \operatorname{Sym}^2(U_{\mathbb R}^*)\otimes_{\mathbb R}\mathbb C
 \cong\operatorname{Sym}^2U^*\oplus\operatorname{End}(U)
                         \oplus\operatorname{Sym}^2U.
\]
The two tensor decompositions we need are
\begin{equation}\label{eq:d-tensor-decomposition}
 \operatorname{End}(U)=\mathbf1\oplus V_{24}\oplus V_{75},
 \qquad \operatorname{Sym}^2U=V_5\oplus V_{50},
\end{equation}
where the subscripts give complex dimensions.
In $\operatorname{End}(U)$ the scalars and the image of
$\mathfrak{sl}(V)$ under the complexification of $\rho$ give the
first two summands. The product of highest weight vectors in
$U\otimes U^*$ generates the module of highest weight
$(1,1,0,-1,-1)$ and dimension $75$, accounting for the remaining
dimensions.

In $\operatorname{Sym}^2U$ the map given by exterior
multiplication is onto $V_5=\Lambda^4 V$. Its kernel contains the
highest weight vector $u\otimes u$ of the module
$V_{50}=S_{(2,2)}V$. This module has dimension $50=55-5$, so it is
the kernel. These dimensions follow from the Weyl dimension formula
\cite[Lectures 6 and 15]{FH1991}. The resulting set of types is
\begin{equation}\label{eq:d-types}
 \mathcal S=\{\mathbf1,V_{24},V_{75},V_5,\overline{V_5},
                              V_{50},\overline{V_{50}}\}.
\end{equation}

To see how often these representations occur on $N$, recall that
in the Peter--Weyl decomposition of $L^2(G/K;\mathbb C)$ the
summand indexed by an irreducible representation $\pi$ is
\[
 V_\pi^*\otimes V_\pi^K,\qquad
 \ell\otimes w\longmapsto f_{\ell,w},\qquad
 f_{\ell,w}(gK)=\ell(\pi(g)w).
\]
Here $w$ must be fixed by $K$ so that $f_{\ell,w}$ is independent
of the representative of $gK$. For any such nonzero $w$, varying
$\ell$ gives one copy of $V_\pi^*$ under left translations. Hence
$\dim V_\pi^K$ counts these copies. The Laplacian commutes with
left translations, so by Schur's lemma it acts on the second factor.

Since $\mathcal S$ is closed under duality,
\begin{equation}\label{eq:d-isotypical}
 \mathcal E=\bigoplus_{\pi\in\mathcal S}V_\pi^*\otimes V_\pi^K
\end{equation}
contains every copy of the seven types. They are all even because
$iI_5$ acts trivially on quadratic forms. The maps $A\mapsto q_A$,
$A\mapsto h_A$ and $A\mapsto t_A$ in \eqref{eq:quadratic-normal-data}
are equivariant because $\nu$ is equivariant. Consequently
$\mathcal W\otimes_{\mathbb R}\mathbb C\subseteq\mathcal E$.

The Laplacian preserves $\mathcal E$ by $G$-invariance and preserves
$\mathcal E^\perp$ by self-adjointness. Proposition~\ref{prop:extension}
gives
\begin{equation}\label{eq:d-complement}
 \mathcal R_N(f)>\frac{2n(n+4)}{n+2}=\frac{198}{5}>\frac{75}{2}
 \quad(0\ne f\in C^\infty(N)\text{ even},\ f\perp\mathcal E).
\end{equation}
The projection of a smooth even eigenfunction onto $\mathcal E^\perp$
is smooth and satisfies the same eigenvalue equation. In the range
of \eqref{eq:d-even-low} this projection must therefore vanish.

It remains to compute $\Delta$ on the spaces $V_\pi^K$ in
\eqref{eq:d-isotypical}. We can treat several of them at once by
working in $\operatorname{End}(U)$ and $\operatorname{Sym}^2U$.
To find the sizes of the two matrices, restrict $U$ to $K$.
This gives the two trivial lines
$\mathbb C u,\mathbb C v$ and three pairwise inequivalent irreducible
modules
\[
 C=\langle e_{13},e_{14},e_{23},e_{24}\rangle,\qquad
 D_1=\langle e_{15},e_{25}\rangle,\qquad
 D_2=\langle e_{35},e_{45}\rangle .
\]
In particular $C$ is the tensor product of the two standard
$\mathrm{SU}(2)$-modules. On $D_1$ and $D_2$ the last factor of $K$
has weight one. By Schur's lemma a $K$-equivariant endomorphism
is arbitrary on the span of $u,v$ and scalar on each of $C,D_1,D_2$.
Thus $\dim\operatorname{End}(U)^K=2^2+1+1+1=7$. The fixed part of
$V_{24}$ consists of trace-free diagonal matrices constant on the
three blocks of \eqref{eq:d-stabilizer}, so has dimension two.

In $\operatorname{Sym}^2U$ the two trivial lines contribute three
invariants. The product of the two invariant alternating forms gives
one invariant in $\operatorname{Sym}^2C$, unique up to scale by
Schur's lemma. No tensor involving $D_1$ or $D_2$ is fixed because
of the last circle factor. Thus $\dim(\operatorname{Sym}^2U)^K=4$.
Since $(\Lambda^4V)^K=\mathbb C e_{1234}$, subtraction in
\eqref{eq:d-tensor-decomposition} gives
\begin{equation}\label{eq:d-multiplicity-spaces}
 \begin{array}{c|ccccc}
 W&\mathbf1&V_{24}&V_{75}&V_5&V_{50}\\ \hline
 \dim W^K&1&2&4&1&3 .
 \end{array}
\end{equation}
The conjugate modules have the same fixed dimensions and conjugate
Laplacian matrices. Thus two calculations, of orders seven and four,
suffice for all seven types.

Both matrices use the same metric on the orbit. We compute it
along the whole section $x_t$, which will also give the volume
formula used to locate the minimal orbit. Write $E_{ij}$ for
matrix units on $V$. An
$\operatorname{Ad}(K)$-invariant complement of $\mathfrak k$ in
$\mathfrak u(5)$ has a basis $X_1,\ldots,X_{18}$ consisting of
\[
 R_{ij}=E_{ij}-E_{ji},\qquad I_{ij}=i(E_{ij}+E_{ji})
\]
for $i<j$ in different blocks of \eqref{eq:d-stabilizer}, together with
\[
 H_{12}=i\operatorname{diag}(1,1,0,0,0),\qquad
 H_{34}=i\operatorname{diag}(0,0,1,1,0).
\]
At $y=x_t=Ru+Sv$, where $R=\cos t$, $S=\sin t$, the tangent
vectors are $\rho(X_a)y$. The metric and its inverse are
\begin{equation}\label{eq:d-orbit-metric}
 g_{ab}=\operatorname{Re}\langle\rho(X_a)y,\rho(X_b)y\rangle,
 \qquad (g^{ab})=(g_{ab})^{-1}.
\end{equation}
For example, \eqref{eq:d-rho} gives
$\rho(R_{13})y=R e_{23}+S e_{14}$ and
$\rho(R_{24})y=-R e_{14}-S e_{23}$. The eight generators mixing
the first two blocks thus occur in four orthogonal pairs. Within
each pair the metric and its inverse are
\begin{equation}\label{eq:d-pair-metric}
 \begin{pmatrix}1&c\\c&1\end{pmatrix},\qquad
 \frac{1}{1-c^2}\begin{pmatrix}1&-c\\-c&1\end{pmatrix},
 \quad
 \begin{array}{c|c}
 \text{pairs}&c\\ \hline
 (R_{13},R_{24}),\ (I_{14},I_{23})&-2RS\\
 (I_{13},I_{24}),\ (R_{14},R_{23})& 2RS .
 \end{array}
\end{equation}
All other generators are orthogonal to each other and to these
pairs. The squared lengths of $R_{i5},I_{i5}$ are $R^2$ for $i=1,2$
and $S^2$ for $i=3,4$. Those of $H_{12},H_{34}$ are $4R^2,4S^2$.
Since $1-4R^2S^2=(R^2-S^2)^2$, we obtain
\begin{equation}\label{eq:d-metric-determinant}
 \det(g)=16 R^{10}S^{10}(R^2-S^2)^8,\qquad
 \sqrt{\det(g)}=\tfrac18\sin^5(2t)\cos^4(2t).
\end{equation}
The stabilizer is the same along the open section, so this density
gives the orbit volume up to a fixed factor. We henceforth take
$R=r$, $S=s$ from \eqref{eq:d-orbit}, so $(1-c^2)^{-1}=9/4$.

The inverse metric tells us how to combine second derivatives
along the orbit. For a unitary representation $\pi$, write
$D_X=d\pi(X)$. The Laplacian acts on $V_\pi^K$ by
\begin{equation}\label{eq:d-laplace}
 \Delta_\pi w=-\sum_{a,b}g^{ab}D_{X_a}D_{X_b}w,\qquad
 \Delta f_{\ell,w}=f_{\ell,\Delta_\pi w}.
\end{equation}
To see this, lift functions to right $K$-invariant functions on $G$.
Differentiation along $g\exp(tX)$ replaces $w$ by $D_Xw$.
Contracting the first derivatives with $g^{ab}$ gives the Dirichlet
form of the quotient, using Haar measure normalized to project to
the volume measure of $N$. The vector fields on $G$ are skew-adjoint
for this measure. Integration by parts gives the minus sign in
\eqref{eq:d-laplace}, and $\operatorname{Ad}(K)$-invariance ensures
that the sum maps $V_\pi^K$ to itself
\cite[Theorem 1 and its corollary]{MU1980}.

A single differentiation can take $w$ out of $V_\pi^K$. We must
therefore perform both differentiations in $V_\pi$ before restricting
the sum to $V_\pi^K$. For irreducible $\pi$, each simple eigenvalue of
$\Delta_\pi$ gives $\dim V_\pi$ independent functions on $N$, one for
each vector in a basis of the dual factor.

We apply \eqref{eq:d-laplace} first to $\operatorname{End}(U)$,
where $G$ acts by conjugation and $D_XM=[\rho(X),M]$.
Write $E_{ab}=ab^*$ for vectors of the exterior basis and $I_F$
for the orthogonal projection onto $F$. We use the ordered basis
\[
 E_{uu},E_{uv},E_{vu},E_{vv},I_C,I_{D_1},I_{D_2}
 \quad\text{of }\operatorname{End}(U)^K .
\]
The first column illustrates how the metric enters the calculation.
Set $Y_a=\rho(X_a)$ and
$L=-\sum_{a,b}g^{ab}Y_aY_b$ on $U$. Expanding the double commutator
in \eqref{eq:d-laplace} and using $Y_a^*=-Y_a$ gives
\begin{equation}\label{eq:d-first-column}
 \Delta_{\operatorname{End}(U)} E_{uu}
 =(Lu)u^*+u(Lu)^*-2\sum_{a,b}g^{ab}(Y_a u)(Y_b u)^* .
\end{equation}
Since $x$ and $\nu_x$ are $K$-fixed,
\eqref{odd-eq-quartic-vector-eigenvalues} and \eqref{eq:d-laplace}
give $Lx=18x$ and $L\nu_x=54\nu_x$. Thus
$Lu=L(rx-s\nu_x)=24u-6\sqrt5\,v$.
For the sum in \eqref{eq:d-first-column}, the off-diagonal terms
of the $R$ and $I$ pairs cancel since
$\rho(I_{ij})u=-i\rho(R_{ij})u$ for $i\le2<j$ and their inverse
metric entries have opposite signs. Each basis vector of $C$ occurs
twice with coefficient $9/4$, each of $D_1$ twice with coefficient
$1/r^2$, and $H_{12}$ sends $u$ to $2iu$. We obtain
\[
 \sum_{a,b}g^{ab}(Y_a u)(Y_b u)^*
 =\tfrac65 E_{uu}+\tfrac92 I_C+\tfrac{12}5 I_{D_1}.
\]
The first column is therefore
$(228/5,-6\sqrt5,-6\sqrt5,0,-9,-24/5,0)^{\mathsf T}$.
Applying the same double commutator to the remaining basis elements gives
\begin{equation}\label{eq:d-end-matrix}
 A_7=\begin{pmatrix}
 228/5&-6\sqrt5&-6\sqrt5&0&-36&-48/5&0\\
 -6\sqrt5&72&0&-6\sqrt5&12\sqrt5&0&0\\
 -6\sqrt5&0&72&-6\sqrt5&12\sqrt5&0&0\\
 0&-6\sqrt5&-6\sqrt5&84&-36&0&-48\\
 -9&3\sqrt5&3\sqrt5&-9&234/5&-24&-24/5\\
 -24/5&0&0&0&-48&354/5&-18\\
 0&0&0&-24&-48/5&-18&258/5
 \end{pmatrix}.
\end{equation}

We need to know which representation contributes each low
eigenvalue, since the circle will act on that representation.
We can locate the adjoint summand using the two diagonal
parameters of $V_{24}^K$. Let
$T=\operatorname{diag}(\alpha,\alpha,\beta,\beta,-2\alpha-2\beta)$.
The endomorphism $\rho(T)$ has coordinates
\[
 (2\alpha,0,0,2\beta,\alpha+\beta,-\alpha-2\beta,-2\alpha-\beta)^{\mathsf T}
\]
in our basis. Applying $A_7$ gives the action on $(\alpha,\beta)$
by the matrix $\left(\begin{smallmatrix}162/5&-42/5\\30&90\end{smallmatrix}\right)$.
The scalar endomorphism has eigenvalue zero. The remaining factor
comes from $V_{75}^K$, so
$\det(\lambda I-A_7)=\lambda P_{24}(\lambda)P_{75}(\lambda)$ with
\begin{equation}\label{eq:d-end-polynomials}
 \begin{aligned}
 P_{24}(\lambda)&=\lambda^2-\tfrac{612}{5}\lambda+3168,\\
 P_{75}(\lambda)&=\tfrac{\lambda-72}{5}
 (5\lambda^3-1242\lambda^2+93168\lambda-2019168).
 \end{aligned}
\end{equation}
The factor $\lambda-72$ can also be read off from the difference of
the second and third columns of \eqref{eq:d-end-matrix}.

The two types $V_5$ and $V_{50}$ occur in the symmetric square.
Here $g$ acts by $M\mapsto(\Lambda^2g)M(\Lambda^2g)^{\mathsf T}$,
so $D_XM=\rho(X)M+M\rho(X)^{\mathsf T}$. Put
$w\odot z=w\otimes z+z\otimes w$. In the ordered basis
\[
 b_1=u\odot u,\quad b_2=u\odot v,\quad b_3=v\odot v,\quad
 b_4=e_{13}\odot e_{24}-e_{14}\odot e_{23}
\]
of $(\operatorname{Sym}^2U)^K$, formula \eqref{eq:d-laplace} gives
\begin{equation}\label{eq:d-sym-matrix}
 B=\begin{pmatrix}
 252/5&-6\sqrt5&0&-6\sqrt5\\
 -12\sqrt5&72&-12\sqrt5&36\\
 0&-6\sqrt5&108&-6\sqrt5\\
 -6\sqrt5&18&-6\sqrt5&54
 \end{pmatrix}.
\end{equation}
Exterior multiplication sends $b_2$ to $2e_{1234}$ and $b_4$ to
$-4e_{1234}$, killing $b_1,b_3$. Since the squared lengths of
$b_2,b_4$ are $2,4$, its adjoint sends $e_{1234}$ to $b_2-b_4$.
This vector spans $V_5^K$ and has eigenvalue $36$ by
\eqref{eq:d-sym-matrix}. On the kernel $V_{50}^K$ the characteristic
polynomial is
\begin{equation}\label{eq:d-sym-polynomial}
 P_{50}(\lambda)=\frac{\det(\lambda I-B)}{\lambda-36}
 =\tfrac15(5\lambda^3-1242\lambda^2+93096\lambda-2021760).
\end{equation}

The two matrices need not look symmetric because the chosen
bases are not orthonormal. Their Gram matrices are
$H_7=\operatorname{diag}(1,1,1,1,4,2,2)$ and
$H_4=\operatorname{diag}(4,2,4,4)$. In particular $H_7A_7=A_7^{\mathsf T}H_7$ and $H_4B=B^{\mathsf T}H_4$,
as required by self-adjointness.

The smaller root of $P_{24}$ is $\lambda_-=(306-6\sqrt{401})/5$.
Since $P_{24}(36)=288/5$ and $P_{24}(75/2)=-63/4$, it lies in
$(36,75/2)$ and the other root is larger than $75/2$.
To rule out roots of $P_{75}$ and $P_{50}$ throughout the same
range, write $\lambda=(75-t)/2$ with $t\ge0$. Then
\begin{equation}\label{eq:d-shift}
 \begin{aligned}
 80P_{75}(\lambda)&=(t+69)(5t^3+1359t^2+84447t+66069),\\
 -40P_{50}(\lambda)&=5t^3+1359t^2+84159t+108405 .
 \end{aligned}
\end{equation}
Both right hand sides are positive. Thus only the fixed line in
$V_5$ and its conjugate contribute at $36$, and only a simple
eigenline in $V_{24}^K$ contributes at $\lambda_-$. By
\eqref{eq:d-isotypical} the first pair of lines gives $5+5=10$
eigenfunctions and the last line gives $24$. The adjoint module
is self-dual by the trace pairing. The complement estimate
\eqref{eq:d-complement} completes the proof.
\end{proof}

We can now pass to the quotients. By \eqref{eq:basic-eigenspaces}
we need only count the vectors in each of the two eigenspaces
of Proposition~\ref{exc-even} that are fixed by the chosen circle.
On $U$ define
\begin{equation}\label{eq:d-circles}
 J_0=iI_U,\qquad J=\rho(X),\qquad
 X=i\operatorname{diag}(-3/2,1/2,1/2,1/2,1/2).
\end{equation}
For $T=J_0,J$ write $M_T=N/S_T^1$ and $p_T:N\to M_T$ for the
quotient map. We abbreviate $M_{J_0}$ to $M_0$.

\begin{theorem}\label{thm:cp9-both}
The complex structures in \eqref{eq:d-circles} give the two
inequivalent Hopf projections of the exceptional family to $\CP^9(4)$.
The scalar projection $M_0$ is homogeneous of Takagi type D, and $M_J$
is inhomogeneous. Their first positive eigenvalues and multiplicities are
\[
 \begin{array}{@{}lcc@{}}
 \toprule
 \text{Quotient}&\lambda_1&\text{Real multiplicity}\\
 \midrule
 M_0&(306-6\sqrt{401})/5&24\\
 M_J&36&8\\
 \bottomrule
 \end{array}
\]
The real first eigenspace of $M_0$ is the adjoint representation
of $\mathrm{SU}(5)$.
\end{theorem}

\begin{proof}
The scalar action is induced by $\exp(tiI_5/2)$. From
\eqref{eq:d-rho}, $J$ acts by $-i$ on the $e_{1j}$ and by $i$ on
the other basis vectors. Thus $J^2=-I$, and both orthogonal
complex structures preserve the orbits. The quotients are minimal
by Proposition~\ref{prop:basic-spectrum}. The scalar generator is
central and yields Takagi type D \cite[Section 1]{Takagi1973}.
The generator $X$ is noncentral, so the homogeneity criterion of
\cite[Theorem 7.2]{DV} gives an inhomogeneous projection.
Proposition~\ref{prop:complete-projective-list} shows that these
exhaust the two classes.

Let $H_T\subset G$ be the subgroup inducing $S_T^1$ on $U$.
By \eqref{eq:basic-eigenspaces}, $p_T^*$ identifies the quotient
eigenspace with the $H_T$-fixed part of the even eigenspace on $N$.
In the matrix coefficient $f_{\ell,w}(hgK)$ with $h\in H_T$,
the covector becomes $\ell\circ\pi(h)$ while $w$ is unchanged.
Consequently
\begin{equation}\label{eq:d-fixed}
 \mathcal E^{H_T}=\bigoplus_{\pi\in\mathcal S}
              (V_\pi^*)^{H_T}\otimes V_\pi^K .
\end{equation}
The calculation on the second factor has already determined the
eigenvalues. The first factor now tells us how many eigenfunctions
descend.

For $J_0$ the weights on $\Lambda^4V$ and its conjugate are $2$
and $-2$. No nonzero $36$-eigenfunction descends. Conjugation by
a scalar fixes all of $\mathfrak{sl}(V)$, so all $24$ independent
eigenfunctions at $\lambda_-$ in Proposition~\ref{exc-even} descend.

To identify the real eigenspace, observe that a complex
intertwining isomorphism from $\mathfrak{sl}(V)$ to this eigenspace
has a nonzero real or imaginary part on $\mathfrak{su}(5)$.
This part is an isomorphism onto the real first eigenspace by
simplicity of $\mathfrak{su}(5)$ and equality of dimensions.

For $J$, adding the four weights of $X$ gives weight $2$ on
$e_{2345}$ and zero on each of the four basis vectors containing
$e_1$. The conjugate module also has four fixed vectors. Hence the
first positive even eigenvalue $36$ descends with real multiplicity
$4+4=8$.

One of these eigenfunctions can be seen directly in the original
coordinates. The map $z\mapsto z\wedge z$ is equivariant
and takes $x$ to $2rs\,e_{1234}\ne0$. Its coordinate functions
therefore span a copy of $(\Lambda^4 V)^*$, unique by
\eqref{eq:d-multiplicity-spaces}. In particular,
\[
 F_{1234}(z)=2(z_{12}z_{34}-z_{13}z_{24}+z_{14}z_{23})
\]
has eigenvalue $36$ and is $J$-invariant. Its real part descends to
a nonzero eigenfunction since $F_{1234}(x)=\sqrt5/3$.
\end{proof}

\section{The sextic family and its projective quotient}
\label{six-section}\label{sec:g6cp3}

Kotani \cite[pp.~530--531]{Kotani1985} used the diagonal quaternion
group in the homogeneous model of the sextic leaf in $S^7$ to show
that its first positive eigenvalue is $6$. To find the next one,
we use the two commuting actions of $\mathrm{SU}(2)$ on the leaf.
The first acts along the quaternionic Hopf fibers and contains the
complex Hopf circle. The second acts on the base of the quaternionic
fibration.

Each factor contributes one parameter to the spectral calculation.
We shall see that only thirteen pairs of parameters can give an
eigenvalue at most $12$. Of these, just two contribute positive
eigenvalues in this range. The action of the first factor will then
tell us which eigenfunctions descend to the Hopf quotient.

\begin{theorem}\label{six-theorem}
Let $N^6\subset S^7(1)$ be the closed connected embedded minimal
isoparametric hypersurface with six principal curvatures of
multiplicity one. Then
\begin{equation}\label{six-low-spectrum}
 \Spec(\Delta_N)\cap[0,12]=\{0,6,12\},\qquad
 \mathcal E_6(N)=\mathcal E_6^-(N),\qquad
 \mathcal E_{12}(N)=\mathcal E_{12}^+(N).
\end{equation}
The multiplicities of $0$, $6$ and $12$ are $1$, $8$ and $5$,
respectively. In particular, $\lambda_2(N)=12$.
\end{theorem}

We begin by computing the lengths and angles of the vector fields
generated by the two actions. These determine the coefficients of
the Laplacian. The isotropy representation of $G_2/\mathrm{SO}(4)$
realizes $N$ as a principal orbit of
$G=\mathrm{SU}(2)\times\mathrm{SU}(2)$ on $\mathbb C^4$ with its
real Euclidean inner product
\cite[Proposition~2.1 and Lemmas~2.2--2.3]{Miyaoka1993}.

The first factor acts by quaternionic scalars. Writing
$\mathcal Jz=(-\overline z_3,\overline z_2,-\overline z_1,\overline z_0)$,
we take its generators to be
\begin{equation}\label{six-scalar-generators}
 K_1=iI,\qquad K_2=\mathcal J,\qquad K_3=i\mathcal J.
\end{equation}
The second factor acts by the spin-$3/2$ representation. In the
standard orthonormal basis $e_0,\ldots,e_3$ let $Le_0=0$ and
$Le_r=\sqrt{r(4-r)}\,e_{r-1}$ for $1\le r\le3$. Its generators are
\begin{equation}\label{six-spin-generators}
 R_1=i\operatorname{diag}(3,1,-1,-3),\qquad
 R_2=L-L^*,\qquad R_3=i(L+L^*).
\end{equation}
The two triples commute with each other. Within each triple we have
$[K_1,K_2]=2K_3$, $[R_1,R_2]=2R_3$ and their cyclic permutations.

The curve $x_t=(\cos t,0,\sin t,0)$, $0<t<\pi/6$, has unit speed
and meets the orbits orthogonally. In the tangent space to the orbit
the three planes spanned by $K_i x_t,R_i x_t$ are mutually orthogonal.
Since $|K_i x_t|=1$, removing the component of $R_i x_t$ along
$K_i x_t$ gives the coefficients
\[
 c_i=\langle K_i x_t,R_i x_t\rangle,\qquad
 b_i=|R_i x_t-c_iK_i x_t|^2.
\]
For example, $c_1=3\cos^2t-\sin^2t$ and
$b_1=9\cos^2t+\sin^2t-c_1^2$. With $u=\cos2t$, $v=\sin2t$,
the three Gram matrices and their coefficients are
\begin{equation}\label{six-metric-blocks}
 \begin{gathered}
 g_i(t)=\begin{pmatrix}1&c_i\\c_i&c_i^2+b_i\end{pmatrix},\qquad
 c=(1+2u,1-u-\sqrt3v,1-u+\sqrt3v),\\
 b=4\bigl(\sin^2(2t),\sin^2(2t-\pi/3),\sin^2(2t+\pi/3)\bigr).
 \end{gathered}
\end{equation}
Since $\det g_i(t)=b_i$, the orbit volume is proportional to
$\sqrt{b_1b_2b_3}=2\sin(6t)$. Each orbit has constant mean curvature,
so it is minimal precisely where the volume is stationary. This
occurs at $t=\pi/12$. At $x=x_{\pi/12}$ we obtain
\begin{equation}\label{eq:six1metric}
 c=(1+\sqrt3,1-\sqrt3,1),\qquad
 \beta=(b_1^{-1},b_2^{-1},b_3^{-1})=(1,1,1/4).
\end{equation}

We next determine the stabilizer, since it specifies which functions
on $G$ represent functions on $N$. Writing $Q_8$ for the quaternion
group of order eight, we have
\begin{equation}\label{six-stabilizer}
 H=G_x=\{(h,h):h\in Q_8\},\qquad N=G/H.
\end{equation}
Indeed, on the base $\mathbb{HP}^1=S^4(1/2)$ of the quaternionic
Hopf map the second factor acts through $\mathrm{SO}(3)$ by
conjugation on traceless symmetric real $3\times3$ matrices
\cite[p.~187]{Miyaoka1993}. A regular matrix has three distinct
eigenvalues, so its stabilizer consists of the four diagonal sign
changes of determinant one in an eigenbasis. Its inverse image in
$\mathrm{SU}(2)$ has order eight. Each element of this inverse image
has a unique compensating element in the first factor, which acts
simply transitively on the fiber. Finally,
$\exp(\pi R_i/2)x=-K_i x$ and $\exp(\pi K_i/2)=K_i$.
Thus the diagonal quaternion group fixes $x$ and accounts for all
eight elements.

On $G$ use the same symbols $X=K_i,R_i$ for differentiation along
$g\exp(tX)$. The orthonormal pairs obtained from
\eqref{six-metric-blocks} at $x$ are
$K_i$ and $\sqrt{\beta_i}(R_i-c_iK_i)$. Consequently the Laplacian
on right $H$-invariant functions is
\begin{equation}\label{eq:six1lap}
 \Delta_N=-\sum_{i=1}^3 K_i^2-\sum_{i=1}^3\beta_i(R_i-c_iK_i)^2.
\end{equation}
The pulled-back metric on $G$ is left-invariant, with volume a
multiple of Haar measure. The fields are skew-adjoint for this
measure, so the sum of squares gives the Dirichlet form with no
first-order correction. Right translation by $H$ preserves the metric,
hence the operator descends to $G/H$.

As in the preceding section we study one representation at a
time. Here two spins $j,k$, one for each factor of $G$, specify
an irreducible representation. Write $V_j$ for
the irreducible complex representation of $\mathrm{SU}(2)$ of
dimension $2j+1$, where $j\in\{0,1/2,1,\ldots\}$. With
$W_{j,k}=(V_j\otimes V_k)^H$, the Peter--Weyl decomposition reads
\begin{equation}\label{six-peter-weyl}
 L^2(N;\mathbb C)=\widehat{\bigoplus}_{j,k}
 (V_j^*\otimes V_k^*)\otimes W_{j,k}.
\end{equation}
To see how to use this decomposition, consider a matrix coefficient
$g\mapsto\ell(\pi(g)w)$ with $\ell\ne0$. Right $H$-invariance
requires $w\in W_{j,k}$, and differentiation along $g\exp(tX)$
replaces $w$ by $d\pi(X)w$. Thus we need only diagonalize
\eqref{eq:six1lap} on $W_{j,k}$. For each eigenvector there,
varying $\ell$ gives a copy of $V_j^*\otimes V_k^*$ under left
translation. It is on this copy that the Hopf circle acts.

Since $(-1,-1)\in H$ acts by $(-1)^{2(j+k)}$, we need only
$j+k\in\mathbb Z$. The antipodal map is induced by $(-1,1)$ and
acts by $(-1)^{2j}$. The integral pairs therefore give even functions
and the nonintegral half-integer pairs give odd functions.

We can bound both spins before finding a basis of $W_{j,k}$.
Let $\mathcal D_{j,k}$ denote the expression on the right of
\eqref{eq:six1lap} acting on all of $V_j\otimes V_k$. Its restriction
to $W_{j,k}$ represents the Laplacian. The first sum is the Casimir
of the first factor and the second sum is nonnegative, so
\begin{equation}\label{six-j-bound}
 \mathcal D_{j,k}\ge 4j(j+1)I.
\end{equation}
This excludes $j\ge3/2$. The second sum mixes the two actions.
To bound $k$, we estimate how much the terms $c_iK_i$ can cancel
the $R_i$ in \eqref{eq:six1lap}. Since the eigenvalues of $-iR_3$
have absolute value at most $2k$, we have
\begin{equation}\label{six-r-bound}
 -\sum_i\beta_iR_i^2
 =4k(k+1)I+\tfrac34 R_3^2\ge (k^2+4k)I.
\end{equation}
Let $d_j$ be the largest eigenvalue of $-\sum_i\beta_i c_i^2 K_i^2$.
By \eqref{eq:six1metric} the coefficients are $4+2\sqrt3$,
$4-2\sqrt3$ and $1/4$. In spin $1/2$ each $-K_i^2$ is the identity.
In the adjoint representation, of spin one, these operators are
four times the projections onto the three coordinate planes. Thus
\[
 d_0=0,\qquad d_{1/2}=33/4,\qquad d_1=32.
\]
For a unit vector $w$, the reverse triangle inequality applied to
$(\sqrt{\beta_i}R_iw)_i$ and $(\sqrt{\beta_i}c_iK_iw)_i$
bounds the norm of their difference from below by
$\sqrt{k^2+4k}-\sqrt{d_j}$. Taking the positive part before
squaring gives
\begin{equation}\label{six-triangle}
 \langle\mathcal D_{j,k}w,w\rangle\ge 4j(j+1)
 +\bigl(\max\{0,\sqrt{k^2+4k}-\sqrt{d_j}\}\bigr)^2.
\end{equation}
For each $j$ this bound increases once the second term is positive.
The table gives its value at the first excluded $k$.
\[
 \begin{array}{cclc}
 \toprule
 j & \text{values of }k\text{ to check} &\text{first excluded }k&
    \text{lower bound there}\\
 \midrule
 0 & 0,1,2 & 3 & 21\\
 1/2 & 1/2,3/2,5/2,7/2 & 9/2 & (99-\sqrt{5049})/2\\
 1 & 0,1,2,3,4,5 & 6 & 100-16\sqrt{30}\\
 \bottomrule
 \end{array}
\]
Every entry in the last column exceeds $12$. Together with
\eqref{six-j-bound} and the parity restriction, this leaves exactly
thirteen pairs, including those with zero fixed space.

For these thirteen pairs we need a basis of $W_{j,k}$ in which
we can compute the Laplacian explicitly. The coefficient of
$R_3^2$ in \eqref{eq:six1lap} differs from those of $R_1^2,R_2^2$,
so we diagonalize the third generator in both factors.
A simultaneous cyclic permutation of the axes preserves their
orientation and the diagonal subgroup in \eqref{six-stabilizer}.
In the polynomial model of $V_j$ we may thus represent the ordered
triple $(K_1,K_2,K_3)$ by $(E-F,i(E+F),Z)$, where
\begin{equation}\label{six-spin-basis}
 Ee_r=r e_{r-1},\qquad Fe_r=(2j-r)e_{r+1},\qquad
 Ze_r=2i(j-r)e_r,\qquad 0\le r\le2j.
\end{equation}
Here $e_r$ is the monomial of bidegree $(2j-r,r)$ and terms outside
the indicated range vanish. The basis is orthogonal with
$\|e_r\|^2=\binom{2j}{r}^{-1}$, so $E^*=F$. In particular, the
generators are skew-adjoint and their negative sum of squares is
$4j(j+1)I$. We use the same convention for $(R_1,R_2,R_3)$ on $V_k$.

To find the vectors fixed by $H$, it suffices to impose invariance
under two generators of $Q_8$ acting diagonally. On $V_j$ they act by
\begin{equation}\label{six-quaternion-action}
 \exp(\pi Z/2)e_r=i^{2j-2r}e_r,\qquad
 \exp\bigl(\pi(E-F)/2\bigr)e_r=(-1)^{2j-r}e_{2j-r}.
\end{equation}
Write $f_{rs}=e_r^{(j)}\otimes e_s^{(k)}$ and $h=j+k-r-s$.
The first diagonal generator fixes precisely the $f_{rs}$ with
$h$ even. On their span the second interchanges $(r,s)$ and
$(2j-r,2k-s)$ with sign $(-1)^{r+s}$. We keep the smaller index
pair in lexicographic order and use the nonzero vectors
\begin{equation}\label{eq:six1basis}
 u_{rs}=(\sqrt3)^{h/2}
 \bigl(f_{rs}+(-1)^{r+s}f_{2j-r,2k-s}\bigr)
\end{equation}
in that order. These vectors have disjoint supports and form an
orthogonal basis of $W_{j,k}$. If the two index pairs coincide,
the formula gives either zero or twice the original vector.

The scalar factor in \eqref{eq:six1basis} makes the restriction
matrix $B_{j,k}$ of $\Delta_N$ rational. To see this, let
$E_1,F_1$ and $E_2,F_2$ act on the first and second tensor factors,
respectively. Form the squares in \eqref{eq:six1lap} on the full
tensor product before restricting to $W_{j,k}$, since the individual
generators need not preserve the fixed space. Substituting
\eqref{six-spin-basis} into \eqref{eq:six1lap}, with $u=j-r$ and
$v=k-s$, gives
\begin{equation}\label{six-matrix-recipe}
 \begin{aligned}
 \mathcal D_{j,k} f_{rs}
 &=\bigl(20j(j+1)+4k(k+1)-15u^2-3v^2-2uv\bigr)f_{rs}\\
 &\quad+4\sqrt3\,(E_1E_2+F_1F_2-E_1^2-F_1^2)f_{rs}\\
 &\quad-4(E_1F_2+F_1E_2)f_{rs}.
 \end{aligned}
\end{equation}
For example, the mixed terms arise from
$2\sum_i\beta_i c_iK_iR_i$. The first two axes give
$4\sqrt3(E_1E_2+F_1F_2)-4(E_1F_2+F_1E_2)$ and the third contributes
$-2uv$. In \eqref{six-matrix-recipe} precisely the terms carrying
$\sqrt3$ change $h/2$ by one in absolute value. Reflection of an
index pair negates $h/2$, preserving its parity. Thus all powers of
$\sqrt3$ in the resulting coefficients of the $u_{rs}$ are even.

Of the thirteen pairs, $(0,0)$ gives the constants and
\eqref{eq:six1basis} gives $W_{0,1}=W_{1,0}=0$. We now examine
the two pairs that contribute positive eigenvalues through $12$.

For $(j,k)=(0,2)$ the representatives
are $(0,0)$ and $(0,2)$. The off-diagonal terms in
\eqref{six-matrix-recipe} vanish, and the diagonal coefficient
$24-3(2-s)^2$ gives
\begin{equation}\label{six-even-first-block}
 B_{0,2}=\begin{pmatrix}12&0\\0&24\end{pmatrix}.
\end{equation}

For $(j,k)=(1/2,3/2)$ the ordered basis is
$u_{00}=\sqrt3(f_{00}+f_{13})$, $u_{02}=f_{02}+f_{11}$.
We first apply \eqref{six-matrix-recipe} to one term of each
basis vector. This gives
\[
 \begin{aligned}
 \mathcal D_{1/2,3/2} f_{00}&=18 f_{00}+12\sqrt3 f_{11},\\
 \mathcal D_{1/2,3/2} f_{02}&=26 f_{02}+4\sqrt3 f_{13}-8 f_{11}.
 \end{aligned}
\]
Adding the reflected terms as in \eqref{eq:six1basis} gives
$\mathcal D_{1/2,3/2}u_{00}=18u_{00}+36u_{02}$ and
$\mathcal D_{1/2,3/2}u_{02}=4u_{00}+18u_{02}$. Hence
\begin{equation}\label{six-odd-small-blocks}
 B_{1/2,3/2}=\begin{pmatrix}18&4\\36&18\end{pmatrix},\qquad
 \det(\lambda I-B_{1/2,3/2})=(\lambda-6)(\lambda-30).
\end{equation}

For the other eight pairs we only need to know that every eigenvalue
exceeds $12$. We can test this by elimination. Our basis is orthogonal,
but its vectors may have different lengths. Normalizing them makes
the matrix Hermitian and leaves every leading principal minor
unchanged, since the change of basis is diagonal. By Sylvester's
criterion it suffices to show that all pivots of $B_{j,k}-12I$
are positive when we eliminate without row exchanges.

Start with $A=B_{j,k}-12I$. At each step let $d$ be the current
order of $A$, record the pivot $p=A_{11}$ and replace $A$ by
its Schur complement
\begin{equation}\label{six-elimination}
 A_{JJ}-A_{J1}A_{1J}/p,\qquad J=\{2,\ldots,d\},
\end{equation}
until no rows remain. The product of the first $q$ pivots is the
leading principal minor of order $q$. For instance, when $j=k=1$
the basis consists of $\sqrt3(f_{00}+f_{22})$, $f_{02}+f_{20}$ and
$2f_{11}$. Equations~\eqref{six-matrix-recipe} and
\eqref{six-elimination} give
\[
 B_{1,1}-12I=
 \begin{pmatrix}16&-8&8\\-24&20&-8\\48&-16&36\end{pmatrix}
 \quad\longmapsto\quad
 \begin{pmatrix}8&4\\8&12\end{pmatrix}
 \quad\longmapsto\quad (8).
\]
Thus the pivots are $16,8,8$. The same recurrence gives the following
table. Each entry is the floor of an exact rational pivot, taken
only after the elimination.
\begin{equation}\label{six-pivot-table}
 \begin{array}{cc@{\qquad}l}
 \toprule
 j& k&\lfloor p_1\rfloor,\ldots,\lfloor p_{\dim W_{j,k}}\rfloor\\
 \midrule
 1/2&1/2&6\\
 1/2&5/2&26,31,13\\
 1/2&7/2&22,54,32,25\\
 1&1&16,8,8\\
 1&2&32,30,28\\
 1&3&28,56,56,33,25,9\\
 1&4&60,88,89,68,47,44\\
 1&5&48,100,128,130,110,64,59,77,80\\
 \bottomrule
 \end{array}
\end{equation}

\begin{proof}[Proof of Theorem~\ref{six-theorem}]
The estimates \eqref{six-j-bound} and \eqref{six-triangle} reduce
the problem to the thirteen pairs listed above. After the constants
and the two zero fixed spaces, \eqref{six-pivot-table} excludes
eight more pairs. Equations~\eqref{six-even-first-block} and
\eqref{six-odd-small-blocks} leave a single eigenline for each of
$12$ and $6$ in the respective fixed spaces. By
\eqref{six-peter-weyl}, as left $G$-modules,
\begin{equation}\label{six-spherical-modules}
 \mathcal E_6(N)\cong V_{1/2}^*\otimes V_{3/2}^*,\qquad
 \mathcal E_{12}(N)\cong V_0^*\otimes V_2^*.
\end{equation}
Their dimensions are $2\cdot4=8$ and $1\cdot5=5$, respectively.
The antipodal element $(-1,1)$ acts by $-1$ on the first space
and by $1$ on the second.
\end{proof}

The decomposition \eqref{six-spherical-modules} also explains why
the two eigenspaces behave differently under the Hopf circle.
The first factor of $G$ acts trivially on the entire $12$-eigenspace.
By Proposition~\ref{prop:complete-projective-list} the complex Hopf
projection is unique up to congruence, so we may take the circle
in this factor generated by $J=K_1$ in \eqref{six-scalar-generators}.
It acts by $z\mapsto e^{it}z$.

\begin{theorem}\label{thm:g6cp3}
Let $M^5\subset\CP^3(4)$ be the Hopf quotient of the hypersurface
in Theorem~\ref{six-theorem}. Then $\lambda_1(M)=12$ with real
multiplicity five. Its first eigenspace is spanned by the coordinate
functions of the minimal Cartan hypersurface $C^3\subset S^4(1/2)$,
pulled back under the induced Riemannian submersion $M\to C$.
\end{theorem}

\begin{proof}
The Hopf circle acts by left translation in the first factor of $G$.
Although we used $K_3$ as the weight axis in \eqref{six-spin-basis},
$K_1$ is conjugate to $K_3$ in the first factor. The circle therefore
has weights $1,-1$ on $V_{1/2}^*$ and acts trivially on $V_0^*$.
It follows from \eqref{six-spherical-modules} that
\begin{equation}\label{six-basic-spaces}
 \mathcal E_6(N)^{S_J^1}=0,\qquad
 \mathcal E_{12}(N)^{S_J^1}=\mathcal E_{12}(N).
\end{equation}
Now \eqref{eq:basic-eigenspaces} of Proposition~\ref{prop:basic-spectrum}
and Theorem~\ref{six-theorem} give the claimed eigenvalue and
multiplicity.

We can identify the five eigenfunctions geometrically. Since the
whole first factor fixes them, they are constant along each
quaternionic Hopf fiber. The quaternionic Hopf map restricts to a
Riemannian submersion
$N\to C\subset\mathbb{HP}^1=S^4(1/2)$ onto a Cartan hypersurface
\cite[Proposition~2.1]{Miyaoka1993}. Its fibers are totally geodesic
unit $3$-spheres. The normal to $N$ is horizontal, the horizontal
second fundamental forms agree under projection, and the vertical
trace vanishes. Thus $C$ is minimal. Dividing each fiber by $S_J^1$
gives a Riemannian submersion $\tau:M\to C$ with totally geodesic
fibers $\CP^1(4)$.

For the position vector $y:C\to S^4(1/2)\subset\R^5$,
Takahashi's identity \cite{Takahashi} and the submersion formula
\cite{BB1982} yield
\begin{equation}\label{six-cartan-pullback}
 \Delta_M(y\circ\tau)=(\Delta_Cy)\circ\tau
 =\frac{3}{(1/2)^2}\,y\circ\tau=12\,y\circ\tau.
\end{equation}
The Cartan orbit spans the irreducible five-dimensional real
$\mathrm{SO}(3)$-module of traceless symmetric matrices. The five
components of $y\circ\tau$ are therefore linearly independent and
form a basis of the real first eigenspace.
\end{proof}

\section{The spherical spectral theorem}
\label{sec:spherical-completion}

Every function on a Hopf quotient lifts to an even function.
To exclude $n$ from the quotient spectrum, we therefore need
to know that every $n$-eigenfunction on the lift is odd.

\begin{proof}[Proof of Theorem~\ref{thm:spherical-main}]
Put $n=2m$. By \eqref{eq:parity-eigenspaces} it suffices to prove
\begin{equation}\label{eq:spherical-parity-gaps}
 \begin{aligned}
 \Spec(\Delta_N|_{L^2_-(N)})\cap(0,2n]&=\{n\},\\
 \Spec(\Delta_N|_{L^2_+(N)})\cap(0,2n]&=\{2n\}.
 \end{aligned}
\end{equation}
For each lift in Proposition~\ref{prop:complete-projective-list},
the entries below give the results proving the two lines of
\eqref{eq:spherical-parity-gaps}.
\[
 \begin{array}{@{}lll@{}}
 \toprule
 \text{Spherical lift}&\text{Odd spectrum}&\text{Even spectrum}\\
 \midrule
 \text{Product}&\text{Prop.~\ref{prop:product}}&\text{Prop.~\ref{prop:product}}\\
 \text{OT--FKM},\ a,b\ge2&
 \text{Thm.~\ref{odd-thm-extension-gap}}&
 \text{Thm.~\ref{thm:even-fkm-interior}}\\
 \text{OT--FKM},\ \min\{a,b\}=1&
 \text{Thm.~\ref{thm:one-spectrum}}&\text{Thm.~\ref{thm:one-spectrum}}\\
 \text{Exceptional quartic }(4,5)&
 \text{Thm.~\ref{odd-thm-extension-gap}}&\text{Prop.~\ref{exc-even}}\\
 \text{Sextic }(1,1)&
 \text{Thm.~\ref{six-theorem}}&\text{Thm.~\ref{six-theorem}}\\
 \bottomrule
 \end{array}
\]
The third row requires a comment on the order of the multiplicities.
Section~\ref{sec:one-spectrum} takes $a=1$. If $a\ge2$ and $b=1$,
the Clifford dimension table \cite[Section~3.5]{FKM} allows only
$(2,1)$ and $(6,1)$. These are orthogonally congruent to
$(1,2)$ and $(1,6)$, respectively \cite[Section~6.5]{FKM}.
An orthogonal congruence commutes with the antipodal map, hence
preserves both parity spaces. This verifies the third row in either
order. Taking the union of the two spectra gives
\eqref{eq:spherical-low-spectrum} and the stated parities.
\end{proof}

The argument also identifies the first eigenspace. In the quartic
case, subtract from an $n$-eigenfunction its orthogonal projection
onto the coordinate functions. The remainder is odd and orthogonal
to the normal coordinates, whose eigenvalue is $3n$. If nonzero, it
would have Rayleigh quotient greater than $2n$ by
Theorem~\ref{odd-thm-extension-gap} or Lemma~\ref{lem:one-comparison}.
Hence the position coordinates span $\mathcal E_n(N)$.

For the product this follows directly from
\eqref{eq:clifford-product-spectrum}. For the sextic,
Theorem~\ref{six-theorem} gives $\dim\mathcal E_n(N)=8$. Its
eight coordinates are independent, since a linear relation
would put the hypersurface in an equator. A closed embedded
hypersurface of the same dimension as the equator would then
coincide with it.

We can now dispense with the Hopf assumption in the quartic case.
Only the family with multiplicities $(2,2)$ is missing from the
table, and its first two positive eigenspaces are known explicitly.

\begin{corollary}\label{cor:all-quartic}
Let $N^n\subset S^{n+1}(1)$ be a closed connected embedded minimal
isoparametric hypersurface with four distinct principal curvatures.
Then
\[
 \Spec(\Delta_N)\cap[0,2n]=\{0,n,2n\},\qquad
 \mathcal E_n(N)=\mathcal E_n^-(N),\qquad
 \mathcal E_{2n}(N)=\mathcal E_{2n}^+(N).
\]
In particular $\lambda_2(N)=2n$.
\end{corollary}

\begin{proof}
The quartic classification \cite{ChiIV} leaves the OT--FKM
families and the two homogeneous non-FKM families. Every OT--FKM
foliation admits the circle generated by $P_0P_1$, which preserves
$\sum_i p_i^2$. The exceptional $(4,5)$ family admits the scalar
circle on $\Lambda^2\mathbb C^5$. Theorem~\ref{thm:spherical-main}
therefore applies to all these families.

For the remaining family $(2,2)$ we have $n=8$.
Ball, Madnick and Semmelmann \cite[Section~3.6]{BMS} give the first
three distinct eigenvalues $0,8,16$ with multiplicities $1,10,5$.
In their notation the components of the position map $x$ and of
the quadratic map $q(x)$ have eigenvalues $8$ and $16$ in our sign
convention \cite[Remark~3.3]{BMS}. Both maps are nonzero and
$\mathrm{SO}(5)$-equivariant, with irreducible targets of dimensions
ten and five. Their images span the targets. The multiplicities
therefore show that their components exhaust the two eigenspaces.
The first map is odd and the second is even.
\end{proof}

For every such quartic hypersurface the first positive eigenvalue
of the real projective image $N/\{\pm I\}$ is $2n$.
Indeed, pullback identifies functions on this image with even
functions on $N$. The corresponding sharp inequality is
\[
 \int_N|\nabla f|^2\,dV\ge 2n\int_N|f|^2\,dV
 \qquad\left(f(-x)=f(x),\quad\int_N f\,dV=0\right),
\]
with equality precisely on $\mathcal E_{2n}(N)$. The same inequality
holds for every lift in Theorem~\ref{thm:spherical-main}.

Passing to a complex Hopf quotient imposes a further condition.
The function must be constant on the entire circle through $x$.
For example, in \eqref{eq:one-eigenspaces} the functions of
weights $\pm2$ are even, but only the weight-zero summand
descends at $4m$.

\begin{corollary}\label{cor:projective-lift}
Let $M^{2m-1}\subset\CP^m(4)$ be a closed connected embedded
minimal isoparametric hypersurface. Its Hopf lift
$N^{2m}=\pi_J^{-1}(M)\subset S^{2m+1}(1)$ satisfies
$\lambda_2(N)=4m$. Moreover,
\[
 \lambda_1(M)\ge4m,\qquad
 \lambda_1(M)=4m\quad\Longleftrightarrow\quad
 \mathcal E_{4m}(N)^{S_J^1}\ne\{0\}.
\]
\end{corollary}

\begin{proof}
The lift is isoparametric by \cite[Proposition~2.1 and Remark~2.2]{DV}
and minimal by Proposition~\ref{prop:basic-spectrum}. It is closed
and embedded, and is connected since the base and the fibers are
connected. Now apply Theorem~\ref{thm:spherical-main} and
\eqref{eq:basic-eigenspaces}.
\end{proof}

The product, exceptional quartic and sextic quotients have been
treated in Proposition~\ref{prop:reducible} and
Theorems~\ref{thm:cp9-both} and~\ref{thm:g6cp3}. We turn to the
OT--FKM quotients, for which the choice of Clifford presentation
must be tracked together with the circle.

\section{Hopf quotients of the OT--FKM families}
\label{sec:classification-hopf}

Let $N^{2m}$ be the minimal leaf defined by the Clifford system
$P_0,\ldots,P_a$ in \eqref{eq:FKM-polynomial}, where $a,b\ge1$
and $m=a+b$. For each compatible complex structure $J$,
Theorem~\ref{thm:spherical-main} and \eqref{eq:basic-eigenspaces} give
\begin{equation}\label{eq:all-fkm-hopf-lower}
 \lambda_1(N/S_J^1)\ge4m .
\end{equation}
For equality we need just one nonzero $4m$-eigenfunction fixed
by the circle. To test the Clifford quadrics $p_i$, observe
that for any symmetric matrix $A$,
\begin{equation}\label{eq:fkm-quadric-action}
 q_A(e^{tJ}x)=q_{e^{-tJ}Ae^{tJ}}(x).
\end{equation}
Thus $q_A$ is basic if $A$ commutes with $J$. When $a=1$ and
the circle rotates both Clifford quadrics, the exterior product
from Section~\ref{sec:one-spectrum} supplies the invariant we need.

\begin{lemma}\label{lem:two-fkm-upper-bounds}
Suppose an orthogonal complex structure $J$ satisfies either of
the conditions
\begin{equation}\label{eq:fkm-basic-generators}
 J=\pm P_0P_1
 \qquad\text{or}\qquad
 JP_i=P_iJ\quad(0\le i\le a).
\end{equation}
Then $J$ is compatible and $\lambda_1(N/S^1_J)=4m$.
\end{lemma}

\begin{proof}
Write $p=(p_0,\ldots,p_a)$. A commuting circle fixes every
component of $p$. The circle generated by $P_0P_1$, which we call
the \emph{canonical circle} of this presentation, rotates
$(p_0,p_1)$ through twice the circle parameter and fixes all other
components. Both actions preserve $|p|^2$ and hence every leaf.

On the minimal leaf, \eqref{eq:minimal-level} and
\eqref{eq:Clifford-eigenfunctions} give
\[
 |p|^2=a/m,\qquad \Delta_Np_i=4m p_i .
\]
These formulas hold also when a multiplicity is one. Indeed,
$t_{P_i}=-p_i$ follows from \eqref{eq:fkm-normal-parameters},
and \eqref{eq:Lq-closure} holds for all positive $a,b$.
The rotations generated by the $P_iP_j$, $i<j$, induce all plane
rotations on the values of $p$. Thus $p(N)$ is the entire sphere
of radius $\sqrt{a/m}$. Any $p_i$ now proves equality for a
commuting circle, and $p_2$ does so for the canonical circle
when $a\ge2$.

For $a=1$ the canonical circle rotates the entire pair $(p_0,p_1)$.
In the standard coordinates
\[
 P_0(u,v)=(u,-v),\qquad P_1(u,v)=(v,u),\qquad
 u,v\in\R^{m+1},
\]
it rotates the two vectors $u,v$ into one another, preserving their
exterior product. Its components
\begin{equation}\label{eq:fkm-wedge-components}
 u_i v_j-u_j v_i,\qquad 1\le i<j\le m+1,
\end{equation}
have eigenvalue $4m$ by \eqref{eq:one-exterior}. Moreover,
\[
 4|u\wedge v|^2=(|u|^2+|v|^2)^2-p_0^2-p_1^2=1-1/m>0
\]
on $N$. Thus at least one component is nonzero, proving equality
in \eqref{eq:all-fkm-hopf-lower}. In fact, the weight decomposition
\eqref{eq:one-eigenspaces} shows that the functions in
\eqref{eq:fkm-wedge-components} form a basis of the fixed space.
The first multiplicity for this quotient is therefore $\binom{m+1}{2}$.
\end{proof}

The canonical circle also appears in the construction of Ge and
Huang. In their paper, the statement
\cite[Section 1, Theorem 1.2]{GH} concerns minimal hypersurfaces
whose spherical lift is of OT--FKM type. Their proof makes a
specific choice of circle on that lift. In
\cite[equations (2.3)--(2.5)]{GH} they use $z=u+iv$ together with
the standard blocks for $P_0,P_1$ above.
The generator of scalar multiplication is therefore
\begin{equation}\label{eq:gh-canonical-generator}
 J_{\rm std}(u,v)=(-v,u)=-P_0P_1(u,v).
\end{equation}
The quadratic functions constructed in \cite[Sections 3.1--3.3]{GH}
are basic for this canonical projection, and
\cite[Corollary 1.3]{GH} estimates the multiplicity of $4m$.
The bound \eqref{eq:all-fkm-hopf-lower} shows that $4m$ is the
first positive eigenvalue for this projection.

The same spherical foliation may admit other Hopf projections.
We now determine which of these also attain the lower bound.

\begin{theorem}\label{thm:all-fkm-projections}
Every compatible Hopf quotient of a minimal OT--FKM hypersurface
$N^{2m}$ with positive multiplicities satisfies
$\lambda_1(N/S^1_J)=4m$, except for the homogeneous type-E projection
in $\CP^{15}$. This exception has ordered Clifford multiplicities
$(9,6)$ and, up to orthogonal congruence, generator
$J=\pm P_0P_1\cdots P_9$.
\end{theorem}

\begin{proof}
We first treat $a\le b$. In this range every compatible circle
preserves the space $\mathcal P=\operatorname{span}_{\R}
\{P_0,\ldots,P_a\}$ by conjugation \cite[Theorem 3.3]{DV}.
This allows us to recover the generator of the circle from its
action on $\mathcal P$ whenever that action is nontrivial.
We use the inner product $\tr(PQ)/(2m+2)$ on $\mathcal P$ and
follow \cite[Section 6.1]{DV}.

The infinitesimal action $T(P)=[J,P]$ is skew-adjoint on $\mathcal P$.
Since $J^2=-I$,
\[
 T^2(P)=-2(P+JPJ),\qquad T^3=-4T.
\]
If $T=0$, the circle commutes with all $P_i$. Otherwise choose
a unit $P\in\operatorname{im}T$. Then $T^2(P)=-4P$, so $JP=-PJ$.
It follows that $Q=T(P)/2=JP$ is a unit element of $\mathcal P$
orthogonal to $P$. As $P^2=I$, we have $J=QP$. Choosing an
orthonormal basis of $\mathcal P$ beginning with $Q,P$ gives the
canonical form, without changing the polynomial
\eqref{eq:FKM-polynomial}. Lemma~\ref{lem:two-fkm-upper-bounds}
applies in both cases.

For $a>b$ there are eight presentations up to congruence
\cite[Section 3.2]{DV}. We can reduce several of them to the
preceding case by changing coordinates. An orthogonal congruence
$U$ between foliations carries one minimal leaf to the other.
It also transports the circle, since
\begin{equation}\label{eq:fkm-transport}
 J'=UJU^{-1},\qquad Ue^{tJ}=e^{tJ'}U .
\end{equation}
Thus it induces an isometry between the quotients. This reduces
three presentations to the preceding case by the congruences
\[
 (2,1)\cong(1,2),\qquad (5,2)\cong(2,5),\qquad
 (6,1)\cong(1,6).
\]

For $(4,3)$ and $(8,7)$, write $k_+,k_-$ for the multiplicities
of the two inequivalent irreducible Clifford modules. For $(4,3)$
with $k_+=k_-=1$, the foliation is congruent to $(3,4)$, so
\eqref{eq:fkm-transport} applies again. The other $(4,3)$ foliation,
with $\{k_+,k_-\}=\{0,2\}$, comes from
$\mathrm{Sp}(4)/(\mathrm{Sp}(2)\times\mathrm{Sp}(2))$.
Its unique projective class \cite[Table 3]{DK} is represented
by the canonical circle.

For $(8,7)$ with $\{k_+,k_-\}=\{0,2\}$, the two representatives
are the canonical circle and the circle in the commuting
$\mathrm{SO}(2)$. For $k_+=k_-=1$, only the canonical class
occurs \cite[Theorem 1.1 and Section 3.2]{DK}. All these
representatives satisfy \eqref{eq:fkm-basic-generators}.

For the remaining family $(9,6)$ we need to distinguish the two
circle generators. The foliation comes from the isotropy
representation of
$E_6/(\operatorname{Spin}(10)\cdot\mathrm U(1))$ on $\R^{32}$.
There are two projective classes. The central circle gives the
unique homogeneous class \cite[Section 5.3, type E III, and
Theorem 7.2]{DV}. The Lie algebra of the orthogonal transformations
preserving the leaves is $\mathfrak{spin}(10)\oplus\mathfrak u(1)$
\cite[Section 3.1]{DV}. The bivectors $P_iP_j$, $i<j$, act by
infinitesimal plane rotations on $\mathcal P$ and span a copy of
$\mathfrak{so}(10)$. Its projection to the abelian factor is zero,
so it equals the $\mathfrak{spin}(10)$ summand. Thus $P_0P_1$
represents the noncentral class.

To identify the central generator we compute the common commutant
of these bivectors. We shall use the same calculation in the next
section. For $L=\{i_1<\cdots<i_k\}\subset\{0,\ldots,9\}$, write
$P_L=P_{i_1}\cdots P_{i_k}$ and take $P_\varnothing$ to be the
identity. Every nonempty product has trace zero. Indeed, it
anticommutes with a generator whose index lies in $L$ if $k$ is
even, or outside $L$ if $k$ is odd. For $L\ne L'$ the product
$P_L^{\mathsf T}P_{L'}$ is, up to sign, another nonempty monomial.
Thus the $2^{10}=32^2$ monomials form an orthogonal basis of
$\operatorname{End}_{\R}(\R^{32})$ for the Hilbert--Schmidt
inner product.

Conjugation by $P_iP_j$ changes the sign of $P_L$ precisely when
$L$ contains exactly one of $i,j$. Only the empty and full index
sets give monomials fixed by every such conjugation. The commutant
is therefore the real span of the identity and the volume element
\begin{equation}\label{eq:fkm-central-volume}
 \omega=P_0P_1\cdots P_9,\qquad
 \omega^2=-I,\qquad \omega^{\mathsf T}=-\omega .
\end{equation}
Its only orthogonal complex structures are $\pm\omega$. The
canonical quotient has first eigenvalue $60$ by
Lemma~\ref{lem:two-fkm-upper-bounds}. Theorem~\ref{thm:type-E}
below proves the strict inequality for the central quotient.
\end{proof}

Equation~\eqref{eq:fkm-transport} explains why the choice of
coordinates matters in \eqref{eq:gh-canonical-generator}. Putting
the Clifford system in standard form transports the Hopf generator
as well. On the same $(9,6)$ leaf, the two circles act differently
on the entire $60$-eigenspace, as we now show.

\section{The homogeneous type-E hypersurface in \texorpdfstring{$\mathbb{CP}^{15}$}{CP15}}
\label{sec:E-exact}

Let $N^{30}\subset S^{31}$ be the minimal $(9,6)$ leaf, and set
$J=\omega$ as in \eqref{eq:fkm-central-volume}. The group
$\operatorname{Spin}(10)\cdot\mathrm U(1)$ acts transitively on
$N$. Its central factor acts trivially on $M=N/S_J^1$, so
$\operatorname{Spin}(10)$ acts transitively on $M$. This is
Takagi's type-E hypersurface \cite[Section 1 and Theorem 2.1]{Takagi1973},
\cite[Theorem 7.2]{DV}, \cite[Table 3]{DK}. It is minimal by
Proposition~\ref{prop:basic-spectrum}.

\begin{theorem}\label{thm:type-E}
The minimal homogeneous hypersurface $M^{29}\subset\CP^{15}(4)$
of type E satisfies
\[
 \lambda_1(M)=\frac{290-2\sqrt{2785}}3>60 .
\]
Its real first eigenspace is the adjoint representation of
$\operatorname{Spin}(10)$ and has dimension $45$. For the
canonical projection of the same spherical leaf, the first
eigenvalue is $60$ with multiplicity $16$.
\end{theorem}

\begin{proof}
The canonical circle fixes some of the Clifford quadrics. To
decide whether any eigenfunction at $60$ descends for the
central circle, we need the entire eigenspace. We shall first
find a basis for it, then use the same calculation to locate
the first positive eigenvalue on the central quotient.

We work over $\R$ unless complexification is indicated.
The parameters in \eqref{eq:fkm-normal-parameters} are
\begin{equation}\label{eq:type-e-parameters}
 n=30,\qquad m=15,\qquad (a,b)=(9,6),\qquad
 r^2=\frac35,\qquad s^2=\frac25 .
\end{equation}

We can work in $\mathcal W$ even slightly above $60$. Indeed,
Propositions~\ref{prop:quadratic-closure} and \ref{prop:extension}
give $\Delta_N$-invariance of $\mathcal W$ and the estimate
\begin{equation}\label{eq:E-complement-gap}
 \mathcal R_N(u)\ge\frac{2(n+4)G}{K}>68
 \qquad(0\ne u\in C^\infty(N)\cap L^2_+(N),\ u\perp\mathcal W).
\end{equation}
Here $K<G$ since $a,b\ge3$. The orthogonal projection of an even
eigenfunction onto $\mathcal W^\perp$ is smooth and satisfies the
same eigenvalue equation. Thus every even eigenfunction with
eigenvalue at most $68$ belongs to $\mathcal W$. This includes all
basic eigenfunctions in that range for either circle.

To compute on $\mathcal W$, we group the Clifford monomials
by the number of factors in each product. This number determines
both the symmetry of the matrix and its eigenvalue under
$\mathcal C$. Let $\mathcal A_k$ be the real span of the monomials $P_L$ with
$|L|=k$ from Section~\ref{sec:classification-hopf}. Reversing the
order of the factors and conjugating by the generators give
\begin{equation}\label{eq:type-e-grades}
 A^{\mathsf T}=(-1)^{k(k-1)/2}A,\qquad
 \mathcal C(A)=(-1)^k(10-2k)A
 \qquad(A\in\mathcal A_k).
\end{equation}
Indeed, the $k$ indices in $L$ contribute sign $(-1)^{k-1}$
and the other $10-k$ contribute $(-1)^k$ to $\mathcal C(P_L)$.
The symmetric matrices have grades $0,1,4,5,8,9$. Grade zero gives
constants and grade one is the Clifford span $\mathcal P$.
The remaining symmetric grades are trace-free and orthogonal
to $\mathcal P$, so $\mathcal D$ vanishes on them. For these grades
we may apply \eqref{eq:fkm-coefficient-map} and
\eqref{eq:fkm-coefficient-matrix} with the following values.
\[
 \begin{array}{c|rrrr}
 k&4&5&8&9\\ \hline
 \dim_{\R}\mathcal A_k=\binom{10}{k}&210&252&45&10\\
 \kappa&2&0&-6&8
 \end{array}
\]

The ten Clifford quadrics already give ten eigenfunctions at
$60$. To see how many more there can be, recall that $z=0$ in
\eqref{eq:positive-certificate} corresponds to the eigenvalue
$4m=60$. The constant term vanishes only for $\kappa=-10$ or
$\kappa=8$, and the coefficient of $z$ is positive. Thus only
grade nine in the table can contribute, and the root is simple.

There are ten copies of $B_8$, one for each basis element of
$\mathcal A_9$. Together with the Clifford quadrics this gives an
upper bound of $20$. Indeed, the coefficient spaces, together
with the constants and the Clifford quadrics, map onto
$\mathcal W$ by the construction after
\eqref{eq:fkm-coefficient-matrix}. Passing to the quotient by
the kernel cannot increase the multiplicity. There is no odd
contribution at $60$ by \eqref{eq:spherical-parity-gaps}.

To see that the bound is attained, set $p_i'=q_{JP_i}$. Since
$JP_i=-P_iJ$, equation \eqref{eq:fkm-quadric-action} gives
\begin{equation}\label{eq:type-e-rotation}
 \begin{pmatrix} p_i\\p_i'\end{pmatrix}(e^{tJ}x)
 =\begin{pmatrix}\cos 2t&-\sin 2t\\ \sin 2t&\cos 2t\end{pmatrix}
   \begin{pmatrix} p_i\\p_i'\end{pmatrix}(x).
\end{equation}
Taking $t=\pi/4$ shows that $p_i'$ is a $60$-eigenfunction,
since it is the negative of the pullback of $p_i$ by an isometry.
The ten functions $p_i+\mathrm i p_i'$ are linearly independent
over $\mathbb C$. Indeed, the spin group rotates their indices
by the standard action of $\mathrm{SO}(10)$ because it commutes
with $J$. Their relations form a submodule of the irreducible
complex standard module, and the functions are not all zero.
Their conjugates are independent as well and have the opposite
circle weight by \eqref{eq:type-e-rotation}. Thus the twenty real
functions $p_i,p_i'$ form a basis.

Equation~\eqref{eq:type-e-rotation} leaves no fixed vector for the
central circle. The canonical circle commutes with $J$, so it acts
on the $p_i'$ just as on the $p_i$. It rotates the indices $0,1$
in each list and fixes the other eight. Consequently
\begin{equation}\label{eq:type-e-fixed-dimensions}
 \dim_{\mathbb C}\mathcal E_{60}(N)^{S_J^1}=0,\qquad
 \dim_{\mathbb C}\mathcal E_{60}(N)^{S_{P_0P_1}^1}=16.
\end{equation}
Thus the canonical quotient has first positive eigenvalue $60$
with multiplicity $16$. On the central quotient we must look
above $60$. We can simplify the calculation by averaging over
the central circle before computing any further eigenvalues.

The normal in \eqref{eq:fkm-normal-parameters} is equivariant
under the connected group preserving the leaf. In particular
$\nu(e^{tJ}x)=e^{tJ}\nu(x)$. Averaging $q_A,h_A$ or $t_A$ along
the circle replaces $A$ by
\[
 \overline A=\frac{1}{2\pi}\int_0^{2\pi}e^{-tJ}Ae^{tJ}\,dt .
\]
This projects onto the matrices commuting with $J$, so
\begin{equation}\label{eq:type-e-invariant-data}
 \mathcal W^{S_J^1}
 =\operatorname{span}_{\R}\{q_A,h_A,t_A:A^{\mathsf T}=A,\ AJ=JA\}.
\end{equation}
A Clifford monomial commutes with $J$ precisely in even degree.
Thus only grades four and eight remain after removing the constants.
Their dimensions, together with the scalar dimension, give
$210+45+1=256$, as expected for the Hermitian matrices on
$(\R^{32},J)\cong\mathbb C^{16}$.

For the ordered list $(q_A,rs\,h_A,t_A)$, substituting
\eqref{eq:type-e-parameters} into \eqref{eq:fkm-coefficient-matrix}
gives
\begin{equation}\label{eq:type-e-blocks}
 B_2=\begin{pmatrix}
 62&-28/5&10/3\\
 0&132&40\\
 2&-4/5&598/3
 \end{pmatrix},\qquad
 B_{-6}=\begin{pmatrix}
 62&132/5&-50\\
 0&132&-680/3\\
 2&-4/5&598/3
 \end{pmatrix}.
\end{equation}
For example, the first column of each matrix records
$\Delta_N q_A=62q_A+2t_A$. The characteristic polynomials
$P_\kappa(\lambda)=\det(\lambda I-B_\kappa)$ are
\begin{equation}\label{eq:type-e-polynomials}
 \begin{aligned}
 P_2(\lambda)&=\frac{3\lambda^3-1180\lambda^2+140640\lambda-4896000}{3},\\
 P_{-6}(\lambda)&=\frac{(\lambda-200)(3\lambda^2-580\lambda+24320)}3 .
 \end{aligned}
\end{equation}
The number $123/2$ separates the two smallest roots. Indeed, for
$t\ge0$,
\[
 -P_2\bigl((123-t)/2\bigr)
 =\frac{3t^3+1253t^2+118161t+94959}{24}>0 .
\]
The only root of either polynomial at or below $123/2$ comes
from grade eight and is
\begin{equation}\label{eq:type-e-lowest-root}
 \lambda_-=\frac{290-2\sqrt{2785}}3,\qquad
 60<\lambda_-<\frac{123}{2}.
\end{equation}
The strict bounds follow from $211^2<16\cdot2785<220^2$.
By \eqref{eq:E-complement-gap} and \eqref{eq:type-e-invariant-data},
this is the only possible positive basic eigenvalue up to $123/2$.
It is a simple root of $P_{-6}$, so its multiplicity on the quotient
is at most $\dim\mathcal A_8=45$.

It remains to show that $\lambda_-$ actually occurs. An
eigenvector of the coefficient matrix could lie in the kernel
of $\Phi_A$. We rule this out by evaluating the corresponding
function at a single point.

For the second matrix in \eqref{eq:type-e-blocks}, direct substitution
gives $B_{-6}c=\lambda_-c$ for
\begin{equation}\label{eq:type-e-eigenvector}
 c=\left(249-6\sqrt{2785},\
       \frac{4505-85\sqrt{2785}}{6},\ 1\right)^{\mathsf T}.
\end{equation}
For every $A\in\mathcal A_8$, the function
$f_A=\Phi_A(c)=c_1q_A+c_2rs\,h_A+t_A$ is basic and satisfies
$\Delta_N f_A=\lambda_-f_A$. We construct a point at which both
the position and the normal are fixed by one such $A$.

Take $A=P_1\cdots P_8$. This symmetric involution commutes with
$P_0,P_9$ and anticommutes with $P_1,\ldots,P_8$. Put
\[
 U=\ker(A-I)\cap\ker(P_0-I),\qquad
 V=\ker(A-I)\cap\ker(P_0+I).
\]
The projections $\tfrac14(I+A)(I\pm P_0)$ have trace eight since
$A,P_0,AP_0$ have trace zero. Thus both spaces have dimension eight,
and $P_9$ interchanges them isometrically. Choose unit vectors
$u\in U$, $v\in V$ with $v\perp P_9u$, and set
\[
 x=\alpha u+\beta v,\qquad
 \alpha=\sqrt{(1+r)/2},\qquad \beta=\sqrt{(1-r)/2}.
\]
Then $p_0(x)=r$, and $Ax=x$ forces $p_i(x)=0$ for $1\le i\le8$
by anticommutation. Also $p_9(x)=2\alpha\beta\langle P_9u,v\rangle=0$.
Hence $x\in N$ by \eqref{eq:minimal-level}. At this point $P=rP_0$
and $2\alpha\beta=s$, so \eqref{eq:fkm-normal-parameters} gives
$\nu(x)=\beta u-\alpha v$. Both vectors lie in $\ker(A-I)$, giving
\begin{equation}\label{eq:type-e-test-data}
 (q_A(x),h_A(x),t_A(x))=(1,0,1),\qquad
 f_A(x)=250-6\sqrt{2785}\ne0 .
\end{equation}
Thus $\lambda_-$ occurs and is the first positive eigenvalue of $M$.

The same example determines the multiplicity. The map
$A\mapsto f_A$ intertwines conjugation on $\mathcal A_8$
with the action on functions by inverse pullback, since the normal
is equivariant. The spin group acts on $\mathcal P$ by rotations.
Antisymmetrized Clifford multiplication identifies
$\Lambda^8\mathcal P$ with $\mathcal A_8$, sending each ordered
basis wedge to the corresponding monomial. Hodge duality
therefore gives equivariant isomorphisms
\[
 \mathcal A_8\cong\Lambda^8\mathcal P
 \cong\Lambda^2\mathcal P\cong\mathfrak{so}(10).
\]
The adjoint module is irreducible over $\R$ because
$\mathfrak{so}(10)$ is simple. The nonzero map in
\eqref{eq:type-e-test-data} is consequently injective. Its image
attains the upper bound of $45$ and, by \eqref{eq:basic-eigenspaces},
descends to the entire real first eigenspace of $M$.
\end{proof}

\section{The projective spectral theorem}
\label{sec:projective-completion}

\begin{proof}[Proof of Theorem~\ref{thm:projective-main}]
Let $N=\pi_J^{-1}(M)$. By Corollary~\ref{cor:projective-lift},
we have $\lambda_1(M)\ge4m$. It remains to decide whether the
circle fixes a nonzero vector in $\mathcal E_{4m}(N)$.

For a product, the real part of $z_1\overline{w_1}$ provides such
a vector by Proposition~\ref{prop:reducible}. For the sextic lift
the five coordinate functions from the Cartan hypersurface all
descend by Theorem~\ref{thm:g6cp3}. This leaves the two quartic
cases in Proposition~\ref{prop:complete-projective-list}.

For the exceptional quartic $(4,5)$, the two circles act differently
on the components of $z\wedge z$. By Theorem~\ref{thm:cp9-both},
the noncentral circle retains eight real eigenfunctions at $36$,
whereas the scalar circle retains none. Its first positive invariant
eigenvalue is $(306-6\sqrt{401})/5$.

For an OT--FKM lift, Theorem~\ref{thm:all-fkm-projections} gives
equality for every projection except the central circle on the
$(9,6)$ family. For that circle Theorem~\ref{thm:type-E} gives
$(290-2\sqrt{2785})/3$ as the first positive invariant eigenvalue.
This exhausts the list. The two values are strictly greater than
$4m$ by \eqref{eq:projective-exceptional-gaps}.
\end{proof}

For each exceptional lift, changing the Hopf circle changes
both the first eigenvalue and its multiplicity. The table gives
$(\lambda_1,\dim_{\mathbb C}\mathcal E_{\lambda_1})$ for the two
quotients. The indicated group acts transitively on the
homogeneous quotient.
\[
 \begin{array}{@{}clcc@{}}
 \toprule
 \text{Lift}&\text{Group}&
 \text{Homogeneous}&\text{Inhomogeneous}\\
 \midrule
 (4,5)&\mathrm{SU}(5)&
 \left(\dfrac{306-6\sqrt{401}}5,\,24\right)&(36,\,8)\\[7pt]
 (9,6)&\operatorname{Spin}(10)&
 \left(\dfrac{290-2\sqrt{2785}}3,\,45\right)&(60,\,16)\\[3pt]
 \bottomrule
 \end{array}
\]
On each homogeneous quotient the first eigenspace is the
adjoint representation. This puts a restriction on the rank
of any map formed from first eigenfunctions.

\begin{corollary}\label{cor:first-map}
In each row the two quotients have the same volume and are
nonisometric. On either homogeneous quotient, no map into a
Euclidean space whose components are first eigenfunctions can be
an immersion.
\end{corollary}

\begin{proof}
Both submersions in a row have the same total space and fibers
of length $2\pi$. Proposition~\ref{prop:basic-spectrum} therefore
gives the same quotient volume $\operatorname{vol}(N)/(2\pi)$.
The different first eigenvalues distinguish the two metrics.

Let $G$ be the group in the table and $E$ the real first
eigenspace of the homogeneous quotient $M$. Consider the evaluation
map
\[
 \mathcal F:M\longrightarrow E^*,\qquad
 \mathcal F(p)(u)=u(p).
\]
It is $G$-equivariant for the dual action, where $g$ acts on functions by $u\mapsto u\circ g^{-1}$.
Theorems~\ref{thm:cp9-both} and~\ref{thm:type-E} identify $E$ with
the adjoint module. Using an invariant inner product on $\mathfrak g$,
we may identify $E^*$ with $\mathfrak g$. Transitivity now shows
that $\mathcal F(M)$ is a single adjoint orbit.

Every such orbit has even dimension. Indeed, at $Z$ the formula
\[
 \Omega_Z([X,Z],[Y,Z])=\langle Z,[X,Y]\rangle
\]
defines a nondegenerate alternating form on the tangent space.
Invariance gives $\langle Z,[X,Y]\rangle=\langle[Z,X],Y\rangle$,
which proves both independence of representatives and
nondegeneracy. The map onto the orbit has constant rank by
equivariance, equal to the orbit dimension. Since $\dim M$ is
$17$ or $29$, this rank is strictly less than $\dim M$.
Every map whose components lie in $E$ factors through $\mathcal F$
by a linear map. Its differential therefore vanishes on the
nontrivial kernel of $d\mathcal F$ at every point.
\end{proof}

\medskip
\noindent\textbf{AI Assistance Disclosure.}
\textit{ChatGPT assisted in developing the estimates separately on the decomposition $\mathcal{W}\oplus\mathcal{W}^{\bot}$ of quadratic test functions, the weighted comparison for
multiplicity one, reorganizing the Hopf circles and representation calculations, and revising the English exposition.
The authors take responsibility for the mathematical content and the final manuscript.}

\end{document}